\documentclass[12pt,reqno]{amsart}
\usepackage[a4paper,margin=25mm]{geometry}
\usepackage{amsmath,amssymb,enumerate,ascmac}
\usepackage[dvipdfmx]{graphicx}
\usepackage{color}
\usepackage[all]{xy}
\usepackage{bm}
\usepackage{mathrsfs}
\usepackage{diagbox}
\usepackage{hyperref} 
\usepackage{orcidlink}

\newtheorem{tm}{Theorem}[section]
\newtheorem{lm}[tm]{Lemma}

\newtheorem{re}[tm]{Remark}
\newtheorem{df}[tm]{Definition}
\newtheorem{pr}[tm]{Proposition}

\newtheorem{ex}[tm]{Example}

\allowdisplaybreaks[3]

\makeatletter
\newcommand{\subscripts}[3]{%
  \@mathmeasure\z@\displaystyle{#2}%
  \global\setbox\@ne\vbox to\ht\z@{}\dp\@ne\dp\z@
  \setbox\tw@\box\@ne
  \@mathmeasure4\displaystyle{\copy\tw@_{#1}}%
  \@mathmeasure6\displaystyle{{#2}_{#3}}%
  \dimen@-\wd6 \advance\dimen@\wd4 \advance\dimen@\wd\z@
  \hbox to\dimen@{}\mathop{\kern-\dimen@\box4\box6}%
    }
\makeatother

\newcommand{\R}{\mathbb{R}}
\newcommand{\N}{\mathbb{N}}
\newcommand{\Z}{\mathbb{Z}}
\newcommand{\dd}{\mathrm{d}}
\newcommand{\e}{\mathbf{e}}
\newcommand{\x}{\bm{\mathrm{x}}}

\newcommand{\ve}{\varepsilon}

\newcommand{\del}{\partial}
\newcommand{\ol}{\overline}

\newcommand{\nn}{\nonumber}

\newcommand{\E}{\mathbb{E}}
\newcommand{\X}{\mathbf{X}}

\newcommand{\h}{\mathrm{H}}

\newcommand{\Ker}{\mathrm{Ker}\,}

\newcommand{\la}{\langle}
\newcommand{\La}{\langle\!\langle}
\newcommand{\ra}{\rangle}
\newcommand{\Ra}{\rangle\!\rangle}

\newcommand{\z}{\bm{\mathrm{z}}}
\newcommand{\Hom}{\mathrm{Hom}}

\makeatletter
 
 \@addtoreset{equation}{section}
\makeatother

\begin{document}

\title[State-dependent random walks on crystal lattices]
{State-dependent random walks on crystal lattices and Ornstein--Uhlenbeck processes}
\author[Ryuya Namba]{Ryuya Namba \,\orcidlink{0000-0001-7799-8540}}
\address{
Department of Mathematics,
Faculty of Science,
Kyoto Sangyo University, 
Kyoto 603-8555, Japan}
\email{{\tt{rnamba@cc.kyoto-su.ac.jp}}}
\subjclass[2020]{Primary 60F17; Secondary 60J10, 60J60, 05C81.}
\keywords{crystal lattice, 
random walk, modified standard realization, Ornstein--Uhlenbeck process, invariant measure.}

\begin{abstract}
We construct state-dependent random walks on crystal lattices
by means of the modified standard realization 
of a crystal lattice and a state-dependent perturbation 
of the transition probability. 
We prove that the suitably scaled iterates of 
the associated transition-shift operator 
converge to the Ornstein--Uhlenbeck semigroup, and that
the corresponding linearly interpolated processes 
converge in law to the Ornstein--Uhlenbeck process in a H\"older space. 
The covariance of the limiting diffusion is
normalized by the Albanese metric, while its linear drift is induced by the
state-dependent perturbation. 
We also discuss the cases where the
perturbation matrix varies over the finite quotient graph, 
and obtain analogous limit theorems. 
When the perturbation matrix is constant, symmetric and positive definite 
with respect to the Albanese metric, 
and the one-step covariance operator is uniformly non-degenerate, 
we prove the existence of invariant probability measures 
for the rescaled state-dependent random walks. 
Every sequence of such measures converges weakly to
the product of the invariant measure of the underlying quotient random walk 
and the Gaussian invariant measure of the limiting diffusion.
When the underlying random walk is also symmetric, 
we obtain explicit formulas for reversible probability measures 
on the crystal lattice.
\end{abstract}

\maketitle 

\section{Introduction}
\label{Sect:Introduction}

\subsection{Background and aim}
Limit theorems for random walks constitute a broad and fundamental subject
at the interface of probability theory, analysis, and geometry.
A general principle underlying this subject is that the geometric structure
of the space on which a random walk evolves is inherited by its scaling limit
in an appropriate form.  
It is known that the periodicity of the underlying space plays 
a crucial role in obtaining such limit theorems, as pointed out in \cite{Spitzer}.
We refer to e.g., \cite{Woess,LL,Barlow} for basic results on limit theorems for 
random walks and extensive references therein. 

An important class of discrete spaces with periodicity is provided by
\emph{crystal lattices}, which are periodic infinite graphs equipped with
a free action of a finitely generated abelian group whose quotient is finite.
They include the Euclidean lattices $\Z^d$, the triangular lattices
and hexagonal lattices as fundamental examples.  
Random walks on crystal lattices have been extensively studied from both
probabilistic and geometric points of view.
Kotani, Shirai and Sunada investigated in \cite{KSS} 
a reversible random walk on an infinite graph with a periodicity condition 
and established precise long-time asymptotic
formulas for its transition probabilities.
Kotani and Sunada introduced in \cite{KS01} the \emph{standard realization} 
of a crystal lattice and characterized it as a discrete harmonic map 
satisfying an energy-minimizing property. 
In the related continuous setting, Kotani and Sunada  studied in \cite{KS00-CMP} the
long-time off-diagonal asymptotics of the heat kernel on an abelian covering
of a compact Riemannian manifold.
See also \cite{KS06} for large deviation principles for
random walks on crystal lattices.
These works form a broader research program now known as
\emph{discrete geometric analysis}, which studies discrete objects such as 
graphs and periodic networks by combining methods from geometry,
analysis, topology, and probability theory.
Kotani and Sunada played a significant role in its development by
clarifying that analytic and probabilistic phenomena on infinite graphs
are governed by geometric structures associated with the underlying graphs.
We refer to \cite{S0, S} for basic references on discrete geometric analysis. 
See also [Kot02, Kot04] for related limit theorems and asymptotic behaviors 
of random walks on crystal lattices.

The framework of discrete geometric analysis was applied to the study of 
long-time asymptotics of non-symmetric random walks 
by Ishiwata, Kawabi and Kotani in \cite{IKK}.
Through the \emph{modified standard realization} 
of a crystal lattice, they established two kinds of 
functional central limit theorems for non-symmetric random walks.
To handle the non-trivial drift called the \emph{asymptotic direction}
of the given random walk, they developed two methods. 
One is to introduce the \emph{transition-shift operator} for eliminating the effect 
of the asymptotic direction. 
Consequently, the random walk converges to a Brownian motion whose
covariance matrix is described by the \emph{Albanese metric} associated with
the non-symmetric random walk.
The other is to introduce a family of transition probabilities which
interpolates between the original non-symmetric random walk and its
symmetrization. In this case, 
they obtained a Brownian motion with a constant drift relevant to 
the asymptotic direction as the scaling limit.
These results are regarded as a generalization of 
\emph{Donsker's invariance principle} 
for random walks on the Euclidean lattice $\mathbb{Z}^d$.
We also refer to \cite{Trojan} for asymptotics of the transition functions 
for irreducible random walks on the $d$-dimensional integer lattices, and
\cite{Namba-MJOU} for another central limit theorem for 
non-symmetric random walks on crystal lattices. 
On the other hand, 
it is natural to ask whether discrete geometric analysis can be further 
applied to \emph{state-dependent random walks} whose
scaling limits may have non-constant drifts, which motivates 
a further study in the present paper.

An Ornstein--Uhlenbeck process is a Gaussian Markov process and 
may be regarded as a continuous-time analogue of the discrete-time autoregressive model AR(1). 
When its drift matrix is stable (e.g., when all of its eigenvalues have positive real parts), 
it admits a stationary distribution and exhibits mean-reverting behavior.
Just as Brownian motion arises as the scaling limit of random walks, 
the Ornstein--Uhlenbeck process appears as the scaling limit of suitable 
mean-reverting Markov chains. 
Indeed, discrete approximations of Ornstein--Uhlenbeck processes, or more
generally, diffusion approximations of discrete-state Markov processes
have been studied in several settings. 
In \cite{CS}, the authors showed that a first-order autoregressive process converges 
weakly to an Ornstein--Uhlenbeck process under simple limiting conditions.  
We also refer to \cite{DS} for weak convergence of random autoregressive processes
to Ornstein--Uhlenbeck-type processes and for applications to ruin theory.
On the other hand, a classical example of such approximations is provided by 
the Ehrenfest urn model, whose diffusive scaling limit leads to 
the Ornstein--Uhlenbeck process. See \cite{KM, Iglehart} for classical results. 
More generally, in the theory of density-dependent Markov chains, 
fluctuation processes around stable equilibria converge to some class of 
diffusion processes including the Ornstein--Uhlenbeck processes. 
We refer to \cite{Kur76, Kur78, EK86}. 
Furthermore, \cite{DMS22} investigated a continuous-time multi-type 
Ehrenfest model on an extended star graph and obtained 
an Ornstein--Uhlenbeck process as its scaling limit. 
See also \cite{DCGN, SGJ} for related topics. 
In contrast to these approaches, there seem to be relatively
few works that realize Ornstein--Uhlenbeck processes as scaling limits
of random walks on general periodic graphs. In particular, it seems that a
systematic representation of the drift term and the covariance structure of
the limiting Ornstein--Uhlenbeck process in terms of the geometry of the
underlying graph does not appear to be fully developed.

The purpose of the present paper is to introduce a class of 
state-dependent random walks on crystal lattices
whose transition probabilities are perturbed according to the 
position of the particle.
Under a suitable space-time scaling, we prove that these random walks
converge to an Ornstein--Uhlenbeck process.
Therefore, our construction may be regarded as a geometric extension of
classical discrete approximations of Ornstein--Uhlenbeck processes from
$\mathbb{Z}^d$ to general crystal lattices.
More precisely, the covariance structure of the limiting Ornstein--Uhlenbeck process
is normalized by the Albanese metric associated
with the modified standard realization, while the
state-dependent perturbation gives rise to the
linear drift term of the limiting Ornstein--Uhlenbeck process. 

We also consider a vertex-dependent extension of this framework, 
in which the perturbation matrix depends on the 
state in the finite quotient graph.  
In this case, the drift matrix of the limiting Ornstein--Uhlenbeck process 
is obtained by averaging the local drift matrices with
respect to the invariant measure and the local covariance operators.
Thus, the limit theorems obtained in this paper clarify the
interaction between the geometry of the underlying periodic graph and
the linear drift of the limiting diffusion.

We further study invariant probability measures of the 
rescaled state-dependent random walks.
For a constant perturbation matrix $B$ that is symmetric and
positive definite with respect to the Albanese metric, we prove the
existence of invariant probability measures 
under a uniform non-degeneracy condition on the local
covariance operators of the underlying random walk.
Moreover, we show that every choice of invariant probability measures 
$\{\nu_n\}_{n=1}^\infty$ satisfies
$\nu_n\Longrightarrow m\otimes\mu_B$ as $n \to \infty$,
where $m$ is the invariant probability measure of the underlying random
walk on the finite quotient graph and $\mu_B$ is the Gaussian invariant measure of the
limiting diffusion corresponding to $B$.
Under the $m$-symmetry of the underlying random walk, 
we also construct the explicit reversible invariant
probability measures on the crystal lattice and prove the convergence
of their rescaled push-forwards to $\mu_B$ without the local
non-degeneracy condition.

\subsection{Organization and notation}
The rest of the present paper is organized as follows. 
In Section~\ref{Sect:results}, we introduce the basic notation for
random walks on crystal lattices and state the main results.
After recalling the transition-shift operator associated with the
modified standard realization introduced in \cite{IKK}, 
we define a state-dependent perturbation
of the transition probability and formulate 
the semigroup convergence (Theorem~\ref{Thm:semigroup_convergence})
and the functional limit theorem (Theorem~\ref{Thm:process_convergence}) 
to an Ornstein--Uhlenbeck process.
We also state a vertex-dependent extension of these results, 
in which the perturbation matrix varies over the finite quotient graph.
See Theorems~\ref{Thm:semigroup_convergence2} and \ref{Thm:process_convergence2}. 
Moreover, we state the existence of invariant probability measures
for the rescaled state-dependent random walks and the joint weak convergence of
every sequence of such measures to the product of the invariant
measure of the random walk on the finite quotient graph 
and the Gaussian invariant measure
of the limiting Ornstein--Uhlenbeck process
(Theorem~\ref{Thm:main-invariant-measures}).
In Section~\ref{Sect:RWs}, we review some basics of
discrete geometric analysis on crystal lattices, and 
establish several estimates for the transition
probability twisted by the state-dependent weight function 
(see Lemma~\ref{Lem:twisted_expectation}).  
These estimates identify the first- and second-order coefficients 
which appear in the limiting generator.
Section~\ref{Sect:proof_main_result} is devoted to 
the proof of Theorem~\ref{Thm:semigroup_convergence}. 
We first prove in Lemma~\ref{Lem:generator_convergence} the convergence of the
rescaled discrete generators to the Ornstein--Uhlenbeck generator and
then apply Trotter's approximation theorem to obtain convergence of
the corresponding semigroups.
In Section~\ref{Sect:proof_main_result_2}, we prove the functional
limit theorem. The convergence of finite-dimensional distributions is
deduced from the semigroup convergence and the Markov property, while
tightness in the H\"older space is obtained from uniform moment
estimates for the increments of the interpolated processes 
(see Lemmas~\ref{Lem:tightness}~and~\ref{Lem:Moment_estimate}).
In Section~\ref{Sect:proof_extensions}, we discuss the vertex-dependent
case and explain how the arguments for the constant-matrix case are modified. 
In Section~\ref{Sect:invariant-measures}, 
we prove the existence and the weak convergence of
invariant probability measures for the rescaled state-dependent random walks.
In the symmetric case, we also construct the explicit reversible
invariant probability measures on the crystal lattice and prove
the weak convergence of their rescaled push-forward measures to the Gaussian
invariant measure of the limiting diffusion.
Finally, Section~\ref{Sect:Examples} discusses these results 
on the one-dimensional, triangular, and hexagonal lattices.

In the present paper, we use the following notation. 
Let $\mathcal{U}$ be a locally compact topological space. 

\begin{itemize}
    \item We denote by $C_\infty(\mathcal{U})$
    the space of continuous functions on $\mathcal{U}$ vanishing at infinity. 
    This space is endowed with the supremum norm $\|\cdot\|_\infty$. 
    \item We denote by $C_c(\mathcal{U})$
    the space of compactly supported continuous functions on $\mathcal{U}$. 
    \item We denote by $C_b(\mathcal{U})$
    the space of bounded continuous functions on $\mathcal{U}$. 
    This space is also endowed with the supremum norm $\|\cdot\|_\infty$. 
    \item Let $\mathcal{U}$ be a smooth manifold. We denote by $C_c^\infty(\mathcal{U})$
    the space of compactly supported $C^\infty$-functions on $\mathcal{U}$. 
    \item 
    For a vector space $H$, we denote by $\operatorname{End}(H)$
    the set of all endomorphisms on $H$. 
    \item For $x \in \R$, we denote by $\lfloor x \rfloor$ the largest integer which does not
    exceed $x$. 
    \item Let $(Z, \rho)$ be a metric space, $A \subset Z$, and $z \in Z$. 
    We denote by 
    $\mathrm{dist}_{\rho}(z, A)$ the infimum of $\rho(z, z')$ over $z' \in A$.  
    \item Let $\mu_n$, $n \in \N$, and $\mu$ be probability measures. 
    We denote by $\mu_n \Longrightarrow \mu$ as $n \to \infty$ 
    the weak convergence of a sequence $\{\mu_n\}_{n=1}^\infty$ to $\mu$.
    \item $O(\cdot)$ means the usual Landau big-$O$ symbol. 
    \item $C$ denotes a positive constant that may change at every occurrence.  
\end{itemize}

\section{Main results}
\label{Sect:results}

\subsection{Notation}
In this section, we give a framework of the present paper and 
state the main results. 
Let $X=(V, E)$ be a locally finite, connected and oriented graph. 
For an edge $e \in E$, we denote by $o(e), t(e)$ and $\ol{e}$ 
the origin, the terminus and the inverse edge of $e$, respectively. 
For $x \in V$, we write $E_x=\{e \in E \mid o(e)=x\}$. 
A path of length $k$ is a sequence $c=(e_1,e_2,\dots,e_k)$ 
with $t(e_j)=o(e_{j+1})$ for $j=1,2,\dots,k-1$. 
We write $o(c)=o(e_1)$ and $t(c)=t(e_k)$. 
We denote by $\Omega_{x, n}(X)$ the set of all paths in $X$ of length $n$ 
with $o(c):=o(e_1)=x$, for $x \in V$, $n \in \N \cup\{\infty\}$. 
We also put $\Omega_x(X):=\Omega_{x, \infty}(X)$.
We include the trivial path $c_x$ in $\Omega_{x,0}(X)$, with $o(c_x)=t(c_x)=x$. 
A graph is always endowed with the discrete topology. 

Let $\Gamma$ be a finitely generated torsion-free abelian group of rank $d\in\N$, 
so that $\Gamma\cong\Z^d$.

\begin{df}\label{Def:crystal_lattice}
    Let $X=(V, E)$ be an infinite graph. 
    Suppose that $\Gamma \cong \Z^d$ acts on $X$ freely. 
    An infinite graph $X=(V, E)$ is called the $\Gamma$-crystal lattice 
    if it is a covering graph whose covering transformation group is $\Gamma$, 
    and its quotient graph $X_0=(V_0, E_0)=\Gamma \backslash X$ is finite. 
\end{df}

Let $p \colon E \to (0, 1]$ be a $\Gamma$-invariant \emph{transition probability}. 
Namely, it satisfies 
$p(e)>0$ for $e \in E$, $p(\sigma e)=p(e)$ 
for $\sigma \in \Gamma$ and $e \in E$,  and 
    \[
        \sum_{e \in E_x}p(e)=1, \qquad x \in V. 
    \]
For $x \in V$, this $p$ induces the probability measure $\mathbb{P}_x$
on $\Omega_x(X)$ by the Kolmogorov extension theorem, 
and the \emph{random walk} on $X$ associated with $p$ is defined as 
a time-homogeneous Markov chain $(\Omega_x(X), \mathbb{P}_x, \{w_n\}_{n=0}^\infty)$. 
Namely, $w_0(c) \equiv x$ and 
$w_n(c):=o(e_{n+1})$ for $c=(e_1, e_2, \dots, e_n, \dots) \in \Omega_x(X)$ 
and $n \in \N$.
The covering map $\pi\colon X\to X_0$ induces a random walk on $X_0$ 
with transition probability denoted by the same symbol $p$. 
We also use $\{w_k\}_{k=0}^\infty$ for the canonical process 
on $\Omega_{\pi(x)}(X_0)$, $x\in V$. 

Since $p \colon E_0 \to (0, 1]$ is positive, the random walk on $X_0$ is \emph{irreducible}.
Therefore, it admits the unique invariant probability measure
$m \colon V_0 \to (0,1]$ satisfying
    \begin{equation}\label{Eq:invariant_measure_X_0}
        \sum_{x \in V_0}m(x)=1, \qquad m(x)=\sum_{e \in (E_0)_x}
        p(\ol{e})m\big(t(e)\big), \qquad x \in V_0. 
    \end{equation}
We use the same symbol for its $\Gamma$-invariant lift to $V$.

\begin{df}
    If it holds that
        \begin{equation}\label{Eq:symmetry}
            p(e)m\big(o(e)\big)=p(\ol{e})m\big(t(e)\big), \qquad e \in E_0,
        \end{equation}
    then the random walk on $X_0$ is called {\rm ($m$-)}{\it symmetric}.  
    Otherwise, it is called {\rm ($m$-)}{\it non-symmetric}. 
    In what follows, we put $\widetilde{m}(e):=p(e)m\big(o(e)\big)$
    for $e \in E_0$. 
\end{df}

Let $\h_1(X_0, \R)$ be the first homology group of $X_0$
and $\rho_\R \colon \h_1(X_0, \R) \to \Gamma \otimes \R$ be 
the canonical surjective linear map. 
Then, we define the \emph{homological direction} of the random walk on $X_0$ by
    \begin{equation}\label{Eq:homological_direction}
        \gamma_p := \sum_{e \in E_0}\widetilde{m}(e)e \in \h_1(X_0, \R),
    \end{equation}
and the \emph{asymptotic direction} of the random walk by 
$\rho_\R(\gamma_p) \in \Gamma \otimes \R$. 
    The necessary and sufficient condition for the random walk on $X_0$ 
    to be $m$-symmetric is $\gamma_p=0$ (cf.~\cite[Proposition~2.1]{KS06}). 
    In this case, it is clear that $\rho_{\R}(\gamma_p)=\bm{0}$. 
    However, the condition $\rho_\R(\gamma_p)=\bm{0}$ does not imply 
    the $m$-symmetry of the random walk.  
    For instance, see \cite{IKT} for an example of such cases.

\subsection{Transition-shift operator associated with twisted transition probability}
For a function $f$ on $V$, we put
    \begin{equation*}
        Lf(x):=\sum_{e \in E_x} p(e) f\big(t(e)\big), 
        \qquad x \in V.
    \end{equation*}
Let $\Phi_0\colon X\to\Gamma\otimes\R$ be the $\Gamma$-equivariant 
\emph{modified harmonic realization}, with $\Phi_0(\sigma x)=\Phi_0(x)+\sigma\otimes1$, 
characterized up to translation by
    \begin{equation}\label{Eq:modified_harmonic_realization}
        L\Phi_0(x) - \Phi_0(x)=\sum_{e \in E_x}p(e)
        \left\{\Phi_0\big(t(e)\big)-\Phi_0\big(o(e)\big)\right\}
        =\rho_\R(\gamma_p),
        \qquad x \in V.
    \end{equation}
Here, $L$ acts componentwise on $\Phi_0$. 
See Proposition~\ref{Prop:modified_harmonic_realization} for the construction.

In order to introduce a state-dependent random walk on $X$, 
we introduce a state-dependent perturbation of the transition probability. 
We put 
    \[
        \Psi(x,\z):=\Phi_0(x)-\rho_\R(\z), 
        \qquad x \in V, \, \z \in \h_1(X_0, \R),
    \]
and 
    \[
        \dd \Phi_0(e):= \Phi_0\big(t(e)\big) - \Phi_0\big(o(e)\big), \qquad 
        \ol{\dd \Phi_0}(e) :=\dd\Phi_0(e) - \rho_{\R}(\gamma_p), \qquad e \in E. 
    \]
We note that $\dd \Phi_0 \colon E \to \Gamma \otimes \R$ is $\Gamma$-invariant. 
Hence, it may be regarded as a map on $E_0$.
For a fixed linear operator $B \in \operatorname{End}(\Gamma \otimes \R)$ and $\ve>0$,
we define a state-dependent weight function 
$\omega_\ve^B(x, \z, \cdot) \colon E \to \R$ by
    \begin{equation}\label{Eq:twisted_1-form}
        \omega_\ve^B(x, \z, e)
        :=\ve\left\langle B\Psi(x,\z),\, \ol{\dd \Phi_0}(e) \right\rangle_{g_0}, 
        \qquad x \in V, \, \z \in \h_1(X_0, \R), \,  e \in E,
    \end{equation}
and a \emph{transition probability twisted by $\omega_\ve^B(x, \z, \cdot)$} by 
    \begin{equation}\label{Eq:twisted_transition_probability}
        p_\ve^B(x, \z, e):=\frac{1}{Z_\ve^B(x, \z)}p(e)\exp\left(-\omega_\ve^B(x, \z, e)\right), 
        \qquad x \in V, \, \z \in \h_1(X_0, \R), \, e \in E_x,
    \end{equation}
where $Z_\ve^B(x, \z)>0$ is the normalizing constant, that is,
    \[
        Z_\ve^B(x, \z)
        :=\sum_{e \in E_x}p(e)\exp\left(-\omega_\ve^B(x, \z, e)\right),
        \qquad x \in V, \, \z \in \h_1(X_0, \R).
    \]
By making use of the newly introduced transition probability $p_\ve^B$, 
a modification of the transition operator is defined as follows. 
\begin{df}\label{Def:twisted_transition_operator}
    The transition-shift operator associated with the twisted transition probability $p_\ve^B$, 
    acting on $C_b\big(X \times \h_1(X_0, \R)\big)$, is defined as
    \begin{equation*}
        \mathcal{L}_{\ve, B, \gamma_p} f(x, \z):=
        \sum_{e \in E_x}p_{\ve}^B(x, \z, e) f\big(t(e), \z+\gamma_p\big),
        \qquad x \in V, \, \z \in \h_1(X_0, \R).
    \end{equation*}
\end{df}

\noindent
For $\ve>0$, we also define
$\mathcal{P}_\ve \colon  C_\infty(\Gamma \otimes \R) 
\to C_b\big(X \times \h_1(X_0, \R)\big)$ by 
    \[
        \mathcal{P}_\ve f(x, z):=f\big(\ve\Psi(x,\z)\big)
        =f\big(\ve\{\Phi_0(x)-\rho_{\R}(\z)\}\big), 
        \qquad x \in V, \, \z \in \h_1(X_0, \R). 
    \]
We also define the surjective map 
$J_\ve \colon V \times \h_1(X_0,\R) \to V_0\times(\Gamma\otimes\R)$ by
    \[
        J_\ve(x,\z):=\big(\pi(x),\ve\Psi(x,\z)\big),
        \qquad x \in V, \, \z \in \h_1(X_0, \R).
    \]
Its surjectivity follows from that of $\rho_\R$.

\subsection{Main results}
\label{Subsect:main}
In orthonormal coordinates $(x_1,x_2,\ldots,x_d)$ 
with respect to the Albanese metric $g_0$, we write
$\Delta_{g_0}=-\sum_{i=1}^d (\del^2/\del x_i^2)$ and $\nabla_{g_0}$ 
for the (positive) Laplacian and 
the gradient on $\Gamma \otimes \R$ 
(see Section~\ref{Sect:RWs} for the definition of $g_0$). 
We define
    \begin{equation}\label{Eq:generator_OU}
        \mathcal{A}_Bf(\bm{x})=\frac{1}{2}\Delta_{g_0}f(\bm{x}) 
        +\la B\bm{x}, \nabla_{g_0}f(\bm{x}) \ra_{g_0}. 
    \end{equation}
Let $\mathsf{T}_t^Bf(\bm{x})=\E[f(Y_t^{\bm{x}})]$
for $t \ge 0$ and $\bm{x} \in \Gamma \otimes \R$, 
where $Y^{\bm{x}}$ solves
    \begin{equation}\label{Eq:SDE}
        \dd Y_t^{\bm{x}}=-BY_t^{\bm{x}}\,\dd t+\dd W_t,\qquad 
        Y_0^{\bm{x}}=\bm{x}\in \Gamma \otimes \R,
    \end{equation}
and $W$ is standard Brownian motion on $(\Gamma\otimes\R,g_0)$. 
In particular, we have 
    \[
        Y_t^{\bm{x}}=e^{-tB}\bm{x}+\int_0^t e^{-(t-s)B}\,\dd W_s.
    \]
The Ornstein--Uhlenbeck semigroup $(\mathsf{T}_t^B)_{t\ge0}$ is 
a strongly continuous contraction semigroup on $C_\infty(\Gamma\otimes\R)$, 
generated by the closure of $(-\mathcal A_B,C_c^\infty(\Gamma\otimes\R))$ 
(cf.~\cite[Theorem~2.5 in Chapter~8]{EK86}, see also \cite{DPL}).

We then prove that the $\lfloor nt \rfloor$-fold iterates of 
the transition-shift operator $\mathcal{L}_{n^{-1},B,\gamma_p}$ 
associated with $p_{n^{-1}}^B$
converge to the Ornstein--Uhlenbeck semigroup $(\mathsf{T}_t^B)_{t \ge 0}$. 

\begin{tm}\label{Thm:semigroup_convergence}  
    For $t \ge 0$ and $f \in C_\infty(\Gamma \otimes \R)$, we have 
        \begin{equation}\label{Eq:semigroup_convergence}
            \lim_{n \to \infty}
            \left\|\mathcal{L}_{n^{-1}, B, \gamma_p}^{\lfloor nt \rfloor}
            \mathcal{P}_{n^{-1/2}}f 
            - \mathcal{P}_{n^{-1/2}}\mathsf{T}_t^Bf\right\|_\infty=0.
        \end{equation}
\end{tm}

We fix a reference point $(x_*, \z_*) \in V \times \h_1(X_0, \R)$ 
such that $\Psi(x_*, \z_*)=\bm{0}$. 
Note that such a point $(x_*,\z_*)$ always exists due to 
the surjectivity of $\rho_\R$. 
For $n \in \N$, we define a probability measure
$\mathbb P^{(n),B}_{x_*,\z_*}$ on $\Omega_{x_*}(X)$ 
in the following manner.  
For $e_1, e_2, \dots, e_k \in E$ with $o(e_1)=x_*$ and 
$t(e_i)=o(e_{i+1})$, $i=1, 2, \dots, k-1$, and a cylinder set
    \[
        C=\{c=(e_1',e_2',\dots) \in \Omega_{x_*}(X) 
        \mid e_i'=e_i,\, i=1, 2, \dots, k\},
    \]
we define
    \[
        \mathbb{P}^{(n),B}_{x_*,\z_*}(C)
        :=\prod_{j=1}^k p^B_{n^{-1}}\big(o(e_{j}), 
        \z_*+(j-1)\gamma_p, e_j \big).
    \]
By the Kolmogorov extension theorem, they define a probability measure 
on $\Omega_{x_*}(X)$ with expectation denoted by $\E_{x_*,\z_*}^{(n),B}$. 
Under this measure, the coordinate process $\{w_k\}_{k=0}^\infty$ 
is a Markov chain on $V$, which is time-inhomogeneous in general.
Nevertheless, the augmented process $\{(w_k,\z_*+k\gamma_p)\}_{k=0}^\infty$ 
is time-homogeneous with transition operator $\mathcal{L}_{n^{-1},B,\gamma_p}$.

Let $T>0$ and $C_{\bm{0}}([0, T], \Gamma \otimes \R)$ be the space of 
continuous paths $\omega \colon [0, T] \to \Gamma \otimes \R$ with $\omega_0=\bm{0}$,
endowed with the uniform topology. 
For $\alpha \in (0,1)$, let $C^\alpha_{\bm{0}}([0, T],\Gamma \otimes \R)$
be the space of all continuous paths
$\omega \colon [0, T] \to \Gamma \otimes \R$ satisfying
$\omega_0=\bm{0}$ and
    \[
        \|\omega\|_{\alpha,T}
        :=\sup_{0\le t\le T}\|\omega_t\|_{g_0}
        +\sup_{0\le s<t\le T}\frac{\|\omega_t-\omega_s\|_{g_0}}{|t-s|^\alpha}
        <\infty.
    \]
We denote by
$C^{0,\alpha}_{\bm{0}}([0, T],\Gamma \otimes \R)$
the subspace of all $\omega \in C^\alpha_{\bm{0}}([0, T],\Gamma \otimes \R)$ 
such that
    \[
        \lim_{\delta \to 0}
        \sup_{\substack{0\le s<t\le T\\ |t-s|\le\delta}}
        \frac{\|\omega_t-\omega_s\|_{g_0}}{|t-s|^\alpha}
        =0. 
    \]
We endow it with the $\alpha$-Hölder topology induced by 
$\|\cdot\|_{\alpha,T}$.

For $k\ge0$, we set
    \[
        \zeta_k^{(n)}(c):=n^{-1/2}\Psi\big(w_k(c),\z_*+k\gamma_p\big),
        \qquad c\in\Omega_{x_*}(X).
    \]
For $t\in[0,T]$, we write $k=\lfloor nt\rfloor$ and $r=nt-k$. We then define
    \begin{align*}
        \X_t^{(n),B}(c)&=(1-r)\zeta_k^{(n)}(c)+r\zeta_{k+1}^{(n)}(c)\\
        &=\frac{1}{\sqrt{n}}\left[\Phi_0\big(w_k(c)\big)-\Phi_0(x_*)
        +r\left\{\Phi_0\big(w_{k+1}(c)\big)-\Phi_0\big(w_k(c)\big)\right\}
        -nt\rho_\R(\gamma_p)\right].
    \end{align*}
for $c \in \Omega_{x_*}(X)$ and $t \in [0, T]$. 
For $\alpha\in(0,1/2)$, let $\mathbf{P}_{x_*,\z_*}^{(n),B}$ 
be the law of $\X^{(n),B}$ under $\mathbb{P}_{x_*,\z_*}^{(n),B}$ 
on $C_{\bm 0}^{0,\alpha}([0,T],\Gamma\otimes\R)$. 
Let $\mathbf{P}^B$ denote the law of $Y^{\bm{0}}$ on the same space. 
Notice that the interpolation map $\X_t^{(n),B}$ is independent of $B$, 
while the path measure depends on $B$.

Then, we prove the following functional limit theorem for 
the $\Gamma \otimes \R$-valued state-dependent random walk 
$\{\Psi(w_k, \z_*+k\gamma_p)\}_{k=0}^\infty$ 
on $(\Omega_{x_*}(X), \mathbb{P}_{x_*,\z_*}^{(n),B})$. 

\begin{tm}\label{Thm:process_convergence}
    The sequence $\{\mathbf{P}^{(n),B}_{x_*,\z_*}\}_{n=1}^\infty$ converges 
    weakly to $\mathbf{P}^B$ in 
    $C_{\bm{0}}^{0,\alpha}([0,T],\Gamma\otimes\R)$ as $n \to \infty$. 
\end{tm}

\begin{re}\normalfont
    If $B$ is symmetric and positive definite with respect to $g_0$, 
    the limiting Ornstein--Uhlenbeck semigroup admits 
    a unique invariant probability measure
        \begin{equation}\label{Eq:Gaussian_measure}
            \mu_B(\dd \bm{x})
            =\frac{(\det B)^{1/2}}{\pi^{d/2}}
            \exp\left(-\langle B\bm{x},\bm{x}\rangle_{g_0}\right)\,\dd \bm{x},
        \end{equation}
    where $\dd \bm{x}$ is the Lebesgue measure on $(\Gamma \otimes \R, g_0)$. 
\end{re}

\subsection{Extensions of Theorems~\ref{Thm:semigroup_convergence} 
and \ref{Thm:process_convergence}}

Let $\mathscr B=\{B_x\}_{x\in V_0}$ be a family of linear operators 
on $\Gamma\otimes\R$. 
We replace $B$ by $B_{\pi(x)}$ in 
\eqref{Eq:twisted_1-form}--\eqref{Eq:twisted_transition_probability} 
and Definition~\ref{Def:twisted_transition_operator}, 
and denote the corresponding objects by 
$\omega_\ve^{\mathscr{B}}$, 
$p_\ve^{\mathscr{B}}$ and $\mathcal{L}_{\ve,\mathscr{B},\gamma_p}$, respectively. 
We put
    \[
        B_{\Phi_0}:=\sum_{x\in V_0}m(x)Q_{\Phi_0}(x)B_x,
    \]
where the local covariance operator $Q_{\Phi_0}$ is defined in \eqref{Eq:def_Q} 
and is $\Gamma$-invariant. 
Let $\mathcal A_{\mathscr B}$ and $(\mathsf{T}_t^{\mathscr B})_{t\ge0}$ 
be defined as $\mathcal A_B$ and $(\mathsf{T}_t^B)_{t\ge0}$ with $B$ 
replaced by $B_{\Phi_0}$. 
The corresponding limiting process solves
    \begin{equation}\label{Eq:SDE2}
        \dd Y_t^{\bm x}=-B_{\Phi_0}Y_t^{\bm x}\,\dd t+\dd W_t,
        \qquad Y_0^{\bm x}=\bm x.
    \end{equation}
Note that Lemma~\ref{Lem:covariance_matrix} gives $B_{\Phi_0}=B$ 
if $B_x\equiv B$.

\begin{tm}\label{Thm:semigroup_convergence2}  
    For $t \ge 0$ and $f \in C_\infty(\Gamma \otimes \R)$, we have 
        \begin{equation*}\label{Eq:semigroup_convergence2}
            \lim_{n \to \infty}
            \left\|\mathcal{L}_{n^{-1}, \mathscr B, \gamma_p}^{\lfloor nt \rfloor}
            \mathcal{P}_{n^{-1/2}}f 
            - \mathcal{P}_{n^{-1/2}}\mathsf{T}_t^{\mathscr B}f\right\|_\infty=0.
        \end{equation*}
\end{tm}

Let $\mathbf{X}^{(n), \mathscr{B}}$, $n \in \N$, be a stochastic process
given by the linear interpolation of the state-dependent random walk 
associated with $\mathscr{B}$, 
whose law on $C_{\bm{0}}^{0,\alpha}([0, T], \Gamma \otimes \R)$ is
denoted by $\mathbf{P}_{x_*,\z_*}^{(n), \mathscr{B}}$.
Moreover, let $\mathbf{P}^{\mathscr{B}}$ denote the law of the Ornstein--Uhlenbeck
process corresponding to \eqref{Eq:SDE2} on 
$C_{\bm{0}}^{0,\alpha}([0, T], \Gamma \otimes \R)$.
Then, the extended version of Theorem~\ref{Thm:process_convergence} is as follows.

\begin{tm}\label{Thm:process_convergence2}
    The sequence $\{\mathbf{P}^{(n),\mathscr{B}}_{x_*,\z_*}\}_{n=1}^\infty$ 
    converges weakly to $\mathbf{P}^\mathscr{B}$ 
    in $C_{\bm{0}}^{0,\alpha}([0, T], \Gamma \otimes \R)$ as $n \to \infty$. 
\end{tm}

\subsection{Convergence of invariant measures}
\label{subsec:main-invariant-measures}

We return to the constant-matrix case and discuss invariant
probability measures of the centered, rescaled state-dependent
random walks. For $n\in\mathbb{N}$, we put $\ve_n:=n^{-1/2}$.
For $(x,\bm{y})\in V_0\times(\Gamma\otimes\R)$ and
$e\in(E_0)_x$, we define
    \begin{equation}\label{Eq:scaled-transition-probability}
        p_n^B(x,\bm{y},e)
        :=\frac{p(e)\exp\left(-\ve_n
        \langle B\bm{y},\ol{\dd\Phi_0}(\widetilde e)\rangle_{g_0}\right)}
        {\displaystyle\sum_{e'\in(E_0)_x}p(e')\exp
        \left(-\ve_n\langle B\bm{y},\ol{\dd\Phi_0}(\widetilde e')\rangle_{g_0}\right)},
    \end{equation}
where $\widetilde{e}$ and $\widetilde{e}'$ are lifts of $e$ and $e'$
to $X$, respectively. The corresponding transition operator is defined by
    \begin{equation}\label{Eq:scaled-Markov-operator}
        (K_nf)(x,\bm{y})
        :=\sum_{e\in(E_0)_x}p_n^B(x,\bm{y},e)
        f\left(t(e),\bm{y}+\ve_n\ol{\dd\Phi_0}(\widetilde e)\right).
    \end{equation}
Then, $K_n$ maps
$C_b(V_0\times(\Gamma\otimes\R))$ into itself and preserves
$C_\infty(V_0\times(\Gamma\otimes\R))$.
In particular, it is a Feller Markov operator.
The transition-shift operator extends to bounded measurable functions 
by the same formula. 
For a bounded measurable function $F$ on $V_0\times(\Gamma\otimes\R)$ 
and $k\ge0$, we have 
    \begin{equation}\label{Eq:intertwining-iterate}
        \mathcal{L}_{n^{-1},B,\gamma_p}^{k}(F\circ J_{\ve_n})
        =(K_n^kF)\circ J_{\ve_n}.
    \end{equation}
Then, the reduced Markov chain
    \[
        \xi_k^{(n)}:=J_{\ve_n}(w_k,\z_*+k\gamma_p),\qquad k\ge0,
    \]
under $\mathbb P_{x_*,\z_*}^{(n),B}$ has transition operator $K_n$.

Let $\operatorname{pr}_2:V_0\times(\Gamma\otimes\R)
\to\Gamma\otimes\R$ denote the canonical projection.
For a probability measure $\nu$ on $V_0\times(\Gamma\otimes\R)$, 
we write $\overline\nu:=(\operatorname{pr}_2)_*\nu$ for its spatial marginal
on $\Gamma \otimes \R$.

\begin{tm}\label{Thm:main-invariant-measures}
    Assume that $B$ is symmetric and positive definite with respect
    to $g_0$, and that there exists $\kappa>0$ such that
        \begin{equation}\label{Eq:uniform-nondegeneracy}
            Q_{\Phi_0}(x)\ge\kappa I_{\Gamma\otimes\R},
            \qquad x\in V_0.
        \end{equation}
    Then, for $n\in\mathbb{N}$, the transition operator $K_n$
    admits an invariant probability measure on
    $V_0\times(\Gamma\otimes\R)$. 
    For any sequence $\{\nu_n\}_{n=1}^\infty$ of such invariant probability measures, 
    we have $\nu_n\Longrightarrow m\otimes\mu_B$ and 
    $\ol\nu_n\Longrightarrow\mu_B$ as $n \to \infty$,
    where $\mu_B$ is defined by \eqref{Eq:Gaussian_measure}.
\end{tm}

In particular, when the underlying random walk is $m$-symmetric and $B$ is
symmetric and positive definite with respect to $g_0$, we also
construct explicit reversible invariant probability measures
$\pi_n$ directly on the vertex set $V$. For a fixed
$\z_*\in \h_1(X_0,\R)$, we put
    \[
      \phi_n(x):=\ve_n\Psi(x,\z_*),\qquad x\in V.
    \]
Then, the sequence of rescaled push-forward measures 
$\{(\phi_n)_*\pi_n\}_{n=1}^\infty$ weakly converges
to $\mu_B$ as $n\to\infty$ without the uniform
non-degeneracy assumption \eqref{Eq:uniform-nondegeneracy}. See
Proposition~\ref{Prop:explicit-vertex-measure} for the explicit
Gibbs-type formula and the proof.

\section{Random walks on crystal lattices}
\label{Sect:RWs}

\subsection{Discrete geometric analysis on crystal lattices}
We recall from \cite{KS06,S} discrete geometric analysis on the finite quotient graph $X_0$ 
introduced in Section~\ref{Sect:results}, 
with its transition probability $p$ and invariant measure $m$. 
Let
    \begin{align*}
        C_0(X_0, \R)&:=\left\{ \sum_{x \in V_0} a_x x \, 
        \Big| \, a_x \in \R \right\}, &\quad
        C_1(X_0, \R)&:=\left\{ \sum_{e \in E_0} a_e e \, 
        \Big| \, a_e \in \R, \, \ol{e}=-e \right\}, \\ 
        C^0(X_0, \R)&:=\{f : V_0 \to \R\}, &\quad 
        C^1(X_0, \R)&:=\{\omega : E_0 \to \R \, | \, \omega(\ol{e})=-\omega(e)\},
    \end{align*}
called the \emph{0-chain group}, the \emph{1-chain group}, 
the \emph{0-cochain group}, and the \emph{1-cochain group} of $X_0$, respectively. 
An element of $C^1(X_0, \R)$ is called a \emph{1-form} on $X_0$. 
Let $\del \colon C_1(X_0, \R) \to C_0(X_0, \R)$
and $d \colon C^0(X_0, \R) \to C^1(X_0, \R)$
be the \emph{boundary operator} and the \emph{difference operator} 
defined by $\del(e):=t(e)-o(e)$ and $df(e):=f\big(t(e)\big)-f\big(o(e)\big)$ 
for $e \in E_0$, respectively. 
Then, the \emph{first homology group} $\h_1(X_0, \R)$ and 
the \emph{first cohomology group} of $X_0$ are defined by
    \[
        \h_1(X_0, \R):=\Ker(\del), \qquad \h^1(X_0, \R)
        :=C^1(X_0, \R)/\mathrm{Im}\,(d),
    \]
respectively. 
The \emph{transition operator} 
$L \colon C^0(X_0, \R) \to C^0(X_0, \R)$ associated with $p$ is defined by
    \[
        Lf(x):=(I-\delta_pd)f(x)=
        \sum_{e \in (E_0)_x}p(e)f\big(t(e)\big), 
        \qquad x \in V_0, \, f \in C^0(X_0, \R),
    \]
where $\delta_p \colon C^1(X_0, \R) \to C^0(X_0, \R)$ is given by
    \[
        \delta_p\omega(x):=-\sum_{e \in (E_0)_x}p(e)\omega(e),
         \qquad x \in V_0, \, \omega \in C^1(X_0, \R).
    \]
By invariance of $m$, the homological direction $\gamma_p$ 
in \eqref{Eq:homological_direction} 
satisfies $\del(\gamma_p)=0$ and so $\gamma_p \in \h_1(X_0, \R)$. 
A 1-form $\omega \in C^1(X_0, \R)$ is said to be {\it modified harmonic} if
    \[
        \delta_p\omega(x)+
        {}_{C_1(X_0, \R)}\la \gamma_p, \omega \ra_{C^1(X_0, \R)}
        =0, \qquad x \in V_0.
    \]
We denote by $\mathcal{H}^1(X_0)$ 
the set of modified harmonic 1-forms on $X_0$, and equip it 
with the inner product
    \[
        \La \omega, \eta \Ra_p:=\sum_{e \in E_0}\widetilde{m}(e)\omega(e)\eta(e)
        -\la \gamma_p, \omega \ra \la \gamma_p, \eta \ra, 
        \qquad \omega, \eta \in \mathcal{H}^1(X_0).
    \]
The discrete Hodge--Kodaira theorem 
(cf.~\cite[Lemma 5.2]{KS06}) allows us to identify 
$\mathcal{H}^1(X_0)$ with $\h^1(X_0, \R)$. 
Hence, the inner product $\La \cdot, \cdot \Ra_p$ is also induced on $\h^1(X_0, \R)$.
The transpose ${}^t\!\rho_\R\colon\Hom(\Gamma,\R)\hookrightarrow\h^1(X_0,\R)$ 
identifies $\Hom(\Gamma,\R)$ with a subspace of modified harmonic forms. 
We denote each such representative by the same symbol $\omega$. 
The dual of the inner product on $\Hom(\Gamma,\R)$ induced by 
this injection defines a flat metric $g_0$ on $\Gamma\otimes\R$
through the following diagram
    \[
        \xymatrix{ 
         (\Gamma \otimes \R, g_0) \ar @{<<-}[r]^{\rho_{\R}} 
         \ar @{<->}[d]^{\mathrm{dual}} & \h_1(X_0, \R) 
         \ar @{<->}[d]^{\mathrm{dual}} &\\
         \Hom(\Gamma, \R)  \ar @{^{(}->}[r]_{{}^t\! \rho_{\R}} 
        & \h^1(X_0, \R)  &\hspace{-1.5cm} \cong 
        & \hspace{-1.5cm}\big(\mathcal{H}^1(X_0), \La \cdot , \cdot \Ra_p\big).}
    \]
This metric $g_0$ is called the {\it Albanese metric} on $\Gamma \otimes \R$.

\subsection{The modified standard realizations of crystal lattices}

We say that a piecewise linear map $\Phi \colon X \to \Gamma \otimes \R$ 
is a \emph{periodic realization} of $X$ if  
$\Phi(\sigma x)=\Phi(x)+\sigma \otimes 1$ for 
$\sigma \in \Gamma$ and $x \in V$.
We define a special periodic realization 
$\Phi_0 \colon X \to \Gamma \otimes \R$ by
    \begin{equation}\label{Eq:Albanese_map}
        {}_{\Hom(\Gamma, \R)}\big\la \omega, 
        \Phi_0(x) \big\ra_{\Gamma \otimes \R}
        =\int_{x_*}^x \widetilde{\omega},
        \qquad x \in V, \, \omega \in \Hom(\Gamma, \R),
    \end{equation}
where $x_*$ is a fixed reference point satisfying $\Phi_0(x_*)=\bm{0}$ and
$\widetilde{\omega}$ is the lift of $\omega$ to $X$. 
Here,
    \[
        \int_{x_*}^x \widetilde{\omega}=\int_c \widetilde{\omega}
        :=\sum_{i=1}^n \widetilde{\omega}(e_i)
    \]
for a path $c=(e_1, e_2, \dots, e_n)$ with $o(e_1)=x_*$ and $t(e_n)=x$.
We note that this line integral does not depend on the choice of $c$.
Then, we have the following. 

\begin{pr}[cf.~{\cite[page~854]{KS06}}]\label{Prop:modified_harmonic_realization}
The periodic realization $\Phi_0 \colon V \to \Gamma \otimes \R$ 
defined by \eqref{Eq:Albanese_map} 
satisfies \eqref{Eq:modified_harmonic_realization}.
This $\Phi_0$ is uniquely determined up to translation. 
\end{pr}
We call it the \emph{modified standard realization} when $\Gamma\otimes\R$ 
is equipped with the Albanese metric $g_0$.

\subsection{The transition probability twisted by a state-dependent weight function}

By the periodicity of $\Phi_0$, the increments $\ol{\dd\Phi_0}(e)$ 
take finitely many values and can be regarded as functions on $E_0$. 
In particular, we have
    \begin{align}\label{Eq:bounds}
        \|\ol{\dd\Phi_0}\|_\infty
        :=\max_{e\in E_0}\|\ol{\dd\Phi_0}(\widetilde{e})\|_{g_0}<\infty.
    \end{align}
Moreover, the modified harmonicity \eqref{Eq:modified_harmonic_realization} of $\Phi_0$
is equivalent to 
    \begin{equation}\label{Eq:modified_harmonicity_2}
        \sum_{e \in E_x}p(e)\ol{\dd \Phi_0}(e)=\bm{0} \, (\in \Gamma \otimes \R). 
    \end{equation}
For $\bm{u}, \bm{v}, \bm{x} \in \Gamma \otimes \R$, we write 
$(\bm{u} \otimes \bm{v})\bm{x}=\la \bm{v}, \bm{x}\ra_{g_0}\bm{u}$. 
We then define the $\Gamma$-invariant one-step covariance operator
$Q_{\Phi_0} \colon V \to \operatorname{End}(\Gamma \otimes \R)$ by
    \begin{equation}\label{Eq:def_Q}
        Q_{\Phi_0}(x):=\sum_{e\in E_x}p(e)\,\ol{\dd \Phi_0}(e)\otimes\ol{\dd \Phi_0}(e), 
        \qquad x \in V. 
    \end{equation}
We use the same symbol for the induced operator on $V_0$.
For $x\in V_0$ and $\bm{y}\in\Gamma\otimes\R$, we put
    \[
        Z_x(\bm{y}):=\sum_{e\in(E_0)_x}p(e)
        \exp\left(-\la\bm{y},\ol{\dd\Phi_0}(e)\ra_{g_0}\right),\qquad
        q_x(\bm{y},e):=\frac{p(e)\exp
        \left(-\la\bm{y},\ol{\dd\Phi_0}(e)\ra_{g_0}\right)}{Z_x(\bm{y})}.
    \]
Then, we have 
    \begin{equation}\label{Eq:def-F_x}
        F_x(\bm{y}):=\sum_{e\in(E_0)_x}q_x(\bm{y},e)\ol{\dd\Phi_0}(e)
        =-\nabla_{g_0}\log Z_x(\bm{y}).
    \end{equation}
Note that $F_x(\bm0)=\bm{0}$ by \eqref{Eq:modified_harmonicity_2}. 
A direct differentiation gives
    \begin{equation}\label{Eq:def-DF_x}
        DF_x(\bm{y})=-\sum_{e\in(E_0)_x}q_x(\bm{y},e)
        \{\ol{\dd\Phi_0}(e)-F_x(\bm{y})\}\otimes\{\ol{\dd\Phi_0}(e)-F_x(\bm{y})\}.
    \end{equation}
Hence, we obtain $-DF_x(\bm0)=Q_{\Phi_0}(x)$ and
$0\le -DF_x(\bm{y})\le\|\ol{\dd\Phi_0}\|_\infty^2 I_{\Gamma\otimes\R}$. 
In particular, $F_x$ is globally Lipschitz uniformly for $x\in V_0$.

\begin{lm}\label{Lem:twisted_expectation}
    Let $R>0$. Then, we have
        \begin{align*}
            \sum_{e\in E_x}p_{\ve^2}^B(x,\z,e)\ol{\dd \Phi_0}(e)
            &=-\ve Q_{\Phi_0}(x)B\{\ve \Psi(x,\z)\}+O(\ve^2), \\
            \sum_{e\in E_x}p_{\ve^2}^B(x,\z,e)\ol{\dd \Phi_0}(e)\otimes\ol{\dd \Phi_0}(e)
            &=Q_{\Phi_0}(x)+O(\ve)
        \end{align*}
    as $\ve \to 0$, uniformly in $(x,\z)\in V\times \h_1(X_0,\R)$ with
    $\|\ve\Psi(x,\z)\|_{g_0}\le R$.
\end{lm}

\begin{proof}
    On $\|\ve\Psi(x,\z)\|_{g_0}\le R$, we have 
        \[
            \exp\left(-\ve\la B(\ve\Psi(x,\z)),\ol{\dd\Phi_0(e)}\ra_{g_0}\right)
            =1-\ve\la B(\ve\Psi(x,\z)),\ol{\dd\Phi_0(e)}\ra_{g_0}+O(\ve^2)
        \]
    as $\ve \to 0$. 
    By \eqref{Eq:modified_harmonicity_2}, 
    we have $Z_{\ve^2}^B(x,\z)=1+O(\ve^2)$ as $\ve \to 0$, and hence
        \[
            p_{\ve^2}^B(x,\z,e)=p(e)\{1-\ve\la B(\ve\Psi(x,\z)),
            \ol{\dd\Phi_0(e)}\ra_{g_0}+O(\ve^2)\}
        \]
    as $\ve \to 0$. 
    Therefore, we obtain the desired assertions 
    by using \eqref{Eq:modified_harmonicity_2} and \eqref{Eq:def_Q}.
\end{proof}

\section{Proof of Theorem~\ref{Thm:semigroup_convergence}}
\label{Sect:proof_main_result}

In this section, we give the proof of Theorem~\ref{Thm:semigroup_convergence} 
by applying the classical Trotter approximation theorem 
established in \cite{Trotter}. 
We first prove the following. 

\begin{lm}\label{Lem:covariance_matrix}
    We have 
        \[
            \sum_{x\in V_0}m(x)Q_{\Phi_0}(x)=I_{\Gamma\otimes\R}.
        \]
\end{lm}

\begin{proof}
    Let $\omega_1,\omega_2\in\Hom(\Gamma,\R)$. 
    By using \eqref{Eq:Albanese_map}, we have 
    $\omega_i(\dd\Phi_0(\widetilde{e}))=\omega_i(e)$ 
    for $e \in E_0$ and $\omega_i(\rho_\R(\gamma_p))=\la\gamma_p,\omega_i\ra$
    for $i=1,2$. Therefore, we obtain
        \[
            \sum_{e\in E_0}\widetilde m(e)\,
            \omega_1\big(\ol{\dd\Phi_0}(\widetilde{e})\big)
            \omega_2\big(\ol{\dd\Phi_0}(\widetilde{e})\big)
            =\La\omega_1,\omega_2\Ra_p=g_0^*(\omega_1,\omega_2),
        \]
    where $g_0^*$ denotes the dual inner product of $g_0$. 
    Let $\widehat{\omega}_i \in \Gamma \otimes \R$, $i=1,2$, be 
    the vectors satisfying 
    $\omega_i(\bm{v})=\la \widehat{\omega}_i, \bm{v}\ra_{g_0}$ 
    for $\bm{v} \in \Gamma \otimes \R$. 
    By the definition of $Q_{\Phi_0}$, we have
        \[
            \left\la\left(\sum_{x\in V_0}m(x)Q_{\Phi_0}(x)\right)
            \widehat{\omega}_1, \widehat{\omega}_2\right\ra_{g_0}
            =g_0^*(\omega_1,\omega_2)
            =\la \widehat{\omega}_1,\widehat{\omega}_2 \ra_{g_0}.
        \]
    Since $\omega_1$ and $\omega_2$ are arbitrary, we obtain
    the desired identity.
\end{proof}

\subsection{The convergence of generators}
In this section, we aim to show that the discrete operators 
$(N\ve^2)^{-1}(I-\mathcal{L}_{\ve^2,B,\gamma_p}^N)$
approximate $\mathcal{A}_B$ on $C_c^\infty(\Gamma \otimes \R)$ 
given by \eqref{Eq:generator_OU}. 

\begin{lm}\label{Lem:generator_convergence}
    For $f \in C_c^\infty(\Gamma \otimes \R)$, we have 
        \[
            \left\|\frac{1}{N\ve^2}\left(I-\mathcal{L}_{\ve^2,B,\gamma_p}^N\right)
            \mathcal{P}_\ve f - \mathcal{P}_\ve\mathcal{A}_B f\right\|_\infty \to 0
        \]
    as $N \to \infty$, $\ve \to 0$ and $N^2\ve \to 0$, 
    where $\mathcal{A}_B$ is defined by \eqref{Eq:generator_OU}.
\end{lm}

\begin{proof}
    For $x \in V$, $\z \in \h_1(X_0, \R)$, $N \in \N$ 
    and $c=(e_1, e_2, \dots, e_N) \in \Omega_{x,N}(X)$, we put 
        \begin{align*}
            p_{\ve^2}^B(x,\z, c)
            :\!&=p_{\ve^2}^B(x, \z, e_1)p_{\ve^2}^B\big(o(e_2), \z+\gamma_p, e_2\big)
            \cdots p_{\ve^2}^B\big(o(e_N), \z+(N-1)\gamma_p, e_N\big), \\
            S_N(x, \z, c)
            :\!&=\Psi(t(c),\z+N\gamma_p)-\Psi(x,\z)
            =\sum_{i=1}^N \ol{\dd \Phi_0}(e_i). 
        \end{align*}
    Let $c|_k$ denote its first $k$ edges, with $c|_0=c_x$.
    For simplicity, we write
        \[
            \bm{y}:=\ve\Psi(x,\z),\qquad
            \bm{y}_k(c):=\ve\Psi(t(c|_k),\z+k\gamma_p).
        \]
    For $i,j=1,2,\dots,d$, we also put
        \begin{align*}
            M_{\ve,N}^i(x,\z):\!&=\sum_{c\in\Omega_{x,N}(X)}
            p_{\ve^2}^B(x,\z,c)S_N(x,\z,c)_i, \\
            V_{\ve,N}^{ij}(x,\z):\!&=\sum_{c\in\Omega_{x,N}(X)}
            p_{\ve^2}^B(x,\z,c)S_N(x,\z,c)_i S_N(x,\z,c)_j.
        \end{align*} 
    We fix $x \in V$ and $\z \in \h_1(X_0, \R)$. 
    Since there exists $C>0$ independent of $x \in V$, $\z \in \h_1(X_0, \R)$, 
    $N \in \N$ such that
        \begin{equation}\label{Eq:E1.5}
            \|S_N(x, \z, c)\|_{g_0} \le \sum_{i=1}^N \|\ol{\dd \Phi_0}(e_i)\|_{g_0}
            \le \sum_{i=1}^N \left\{\|\dd \Phi_0\|_\infty 
            + \|\rho_\R(\gamma_p)\|_{g_0}\right\} <CN,
        \end{equation}
    we apply Taylor's formula to obtain
        \begin{align}\label{Eq:E2}
            \frac{1}{N\ve^2}\left(\mathcal{L}_{\ve^2,B,\gamma_p}^{N}-I\right)
            \mathcal{P}_\ve f(x,\z) 
            &=\frac{1}{N\ve}\sum_{i=1}^d\frac{\del f}{\del x_i}(\bm{y})
            M_{\ve,N}^i(x,\z) \nn \\
            &\quad+\frac{1}{2N}\sum_{i,j=1}^d\frac{\del^2f}{\del x_i\del x_j}(\bm{y})
            V_{\ve,N}^{ij}(x,\z)+O(N^2\ve)\nn \\
            &=: I_N^{(1)}(x,\z)+I_N^{(2)}(x,\z)+O(N^2\ve). 
        \end{align}
    Let $K=\operatorname{supp}f\cup
    \operatorname{supp}\mathcal A_Bf$ and put
        \[
            K(\delta):=
            \{\bm{y}\in\Gamma\otimes\R
            \mid \operatorname{dist}_{g_0}(\bm{y},K)<\delta\},
            \qquad \delta>0.
        \]
    Since $N\ve\to0$, we may assume that $CN\ve<1$.
    If $\bm{y}\notin K(1)$, then \eqref{Eq:E1.5} gives
    $f(\bm{y})=f(\bm{y}_N(c))=\mathcal A_Bf(\bm{y})=0$
    for $c\in\Omega_{x,N}(X)$.
    Thus, it is sufficient to consider the case
    $\bm{y}\in K(1)$. In this case, we have 
        \[
            \|\bm{y}_k(c)-\bm{y}\|_{g_0}
            \le Ck\ve\le CN\ve<1,
        \]
    so that $\bm{y}_k(c)\in K(2)$ for $k=0,1,\dots,N$.
    Then, we obtain
        \[
            p_{\ve^2}^B
            \big(o(e_j),\z+(j-1)\gamma_p,e_j\big)
            =p(e_j)\{1+O(\ve)\}
        \]
    uniformly for $c \in \Omega_{x,N}(X)$, which yields
        \begin{equation}\label{Eq:E2.5}
            p_{\ve^2}^B(x,\z,c)
            =p(c)\{1+O(k\ve)\},
        \end{equation}
    uniformly for $k=0,1,\dots,N$ and
    $c\in\Omega_{x,k}(X)$, where
    $p(c)=\prod_{j=1}^k p(e_j)$.
    
    \medskip
    \noindent
    \textbf{Step~1}. 
    We first estimate the term $I_N^{(1)}(x,\z)$. 
    Let us put 
        \[
            b_\ve^{i}(x, \z):=\sum_{e \in E_x}p_{\ve^2}^B(x, \z, e)
            \ol{\dd \Phi_0}(e)_i, \qquad i=1, 2, \dots, d. 
        \]
    Then, we have from the Markov property that
        \begin{align*}
            M_{\ve,N}^{i}(x, \z)
            =\sum_{k=0}^{N-1}\sum_{c \in \Omega_{x,k}(X)}
            p_{\ve^2}^B(x,\z, c)
            b_\ve^i\big(t(c), \z+k\gamma_p\big)
        \end{align*}
    for $i=1, 2, \dots, d$. 
    \eqref{Eq:E1.5} and Lemma~\ref{Lem:twisted_expectation} imply
        \begin{align*}
            b_\ve^i(t(c),\z+k\gamma_p)
            &=-\ve\big(Q_{\Phi_0}(\pi(t(c)))B\bm{y}_k(c)\big)_i+O(\ve^2)\\
            &=-\ve \big(Q_{\Phi_0}(\pi(t(c)))B\bm{y}\big)_i +O((k+1)\ve^2).
        \end{align*}
    This identity and \eqref{Eq:E2.5} lead to
        \begin{align*}
            M_{\ve,N}^i(x,\z) 
            &=-\ve\sum_{k=0}^{N-1}
            \left((L^kQ_{\Phi_0})(\pi(x))B\bm{y}\right)_i+\sum_{k=0}^{N-1}O((k+1)\ve^2) \\
            &=-\ve\sum_{k=0}^{N-1}
            \left((L^kQ_{\Phi_0})(\pi(x))B\bm{y}\right)_i+O(N^2\ve^2).
        \end{align*}
    By applying the ergodic theorem for the transition operator $L$ on $X_0$
    (cf.~\cite[Theorem~3.3]{IKK}) and Lemma~\ref{Lem:covariance_matrix},
    we obtain
        \begin{align}\label{Eq:E3}
            I_N^{(1)}(x,\z)
            &=-\sum_{i=1}^d \frac{\del f}{\del x_i}(\bm{y})\frac{1}{N}
            \sum_{k=0}^{N-1}
            \left((L^kQ_{\Phi_0})(\pi(x))B\bm{y}\right)_i+O(N\ve)\nn \\
            &=-\sum_{i=1}^d \frac{\del f}{\del x_i}(\bm{y})
            \left(B\bm{y}\right)_i+ O\left(\frac{1}{N}\right)+O(N\ve).
        \end{align}
    
    \medskip
    \noindent
    \textbf{Step~2}. 
    We next estimate the term $I_N^{(2)}(x,\z)$. 
    We first consider the second moments of $S_N(x,\z,\cdot)$
    under $\mathbb{P}_x$.
    Recall that $\{S_N(x,\z,\cdot)\}_{N=0}^\infty$ is a 
    martingale under $\mathbb{P}_x$. 
    Moreover, we have 
        \[
            \mathbb{E}_x\left[
            (S_{k+1}(x,\z,\cdot)-S_k(x,\z,\cdot))_i
            (S_{k+1}(x,\z,\cdot)-S_k(x,\z,\cdot))_j
            \mid\mathcal{F}_k\right]
            =Q_{\Phi_0}(\pi(w_k))_{ij}
        \]
    for $i,j=1,2,\dots,d$, where $\E_x$ denotes the expectation 
    under $\mathbb{P}_x$ and $\mathcal{F}_k$ is the filtration generated
    by the first $k$ edges of the path.
    By using the orthogonality of martingale increments, we have
        \[
            \mathbb{E}_x\left[S_{N}(x,\z,\cdot)_i
            S_{N}(x,\z,\cdot)_j\right]
            =\sum_{k=0}^{N-1}\mathbb{E}_x[Q_{\Phi_0}(\pi(w_k))_{ij}]
            =\sum_{k=0}^{N-1}(L^kQ_{\Phi_0})(\pi(x))_{ij}
        \]
    for $i,j=1,2,\dots, d$. 
    In particular, since $V_0$ is finite, we have 
    $\mathbb{E}_x[\|S_N\|_{g_0}^2]\le CN$
    uniformly for $x\in V$.
    Hence, \eqref{Eq:E2.5} gives
        \begin{align*}
            V_{\ve,N}^{ij}(x,\z)
            &=\sum_{c\in\Omega_{x,N}(X)}p(c)\{1+O(N\ve)\}
            S_N(x,\z,c)_iS_N(x,\z,c)_j\\
            &=\mathbb{E}_x\left[S_{N}(x,\z,\cdot)_i
            S_{N}(x,\z,\cdot)_j\right]
            +O(N\ve)\mathbb{E}_x[\|S_N\|_{g_0}^2]\\
            &=\sum_{k=0}^{N-1}(L^kQ_{\Phi_0})(\pi(x))_{ij} +O(N^2\ve).
        \end{align*}
    By applying \cite[Theorem~3.3]{IKK} and
    Lemma~\ref{Lem:covariance_matrix} again, we obtain
        \begin{align}\label{Eq:E4}
            I_N^{(2)}(x,\z)
            &=\frac{1}{2}\sum_{i,j=1}^d\frac{\del^2 f}{\del x_i\del x_j}(\bm{y})
            \frac{1}{N}\sum_{k=0}^{N-1}(L^kQ_{\Phi_0})(\pi(x))_{ij}+O(N\ve)\nn\\
            &=\frac{1}{2}\sum_{i,j=1}^d\frac{\del^2 f}{\del x_i\del x_j}(\bm{y})
            \delta_{ij}+O\left(\frac{1}{N}\right)+O(N\ve)\nn\\
            &=-\frac{1}{2}\Delta_{g_0}f(\bm{y})+O(N^{-1})+O(N\ve).
        \end{align}

    \medskip
    \noindent
    \textbf{Step~3}. 
    \eqref{Eq:E2}, \eqref{Eq:E3} and \eqref{Eq:E4} now lead to
        \begin{align*}
            \frac{1}{N\ve^2}\left(\mathcal{L}_{\ve^2,B,\gamma_p}^{N}-I\right)
            \mathcal{P}_\ve f(x,\z) 
            &=-\frac{1}{2}\Delta_{g_0}f(\bm{y})
            -\sum_{i=1}^d \frac{\del f}{\del x_i}(\bm{y})
            (B\bm{y})_i+ O\left(\frac{1}{N}\right)+O(N^2\ve)\\
            &=-\mathcal{P}_\ve \mathcal{A}_B f(x,\z)
            + O\left(\frac{1}{N}\right)+O(N^2\ve)
        \end{align*}
    as $N \to \infty$, $\ve \to 0$ and $N^2\ve \to 0$,
    which gives the desired convergence. 
\end{proof}

\subsection{The convergence of semigroups}

We apply Lemma~\ref{Lem:generator_convergence} and 
Trotter's approximation theorem (cf.~\cite{Trotter}) 
to prove Theorem~\ref{Thm:semigroup_convergence}. 

\begin{proof}[Proof of Theorem~{\rm\ref{Thm:semigroup_convergence}}]
    Since $\rho_\R \colon \h_1(X_0, \R) \to \Gamma \otimes \R$
    is surjective, the image of the map $(x,\z) \mapsto \ve\Psi(x,\z)$ 
    coincides with $\Gamma \otimes \R$. 
    Hence, it holds that $\|\mathcal{P}_\ve f\|_\infty=\|f\|_\infty$ for 
    $f \in C_\infty(\Gamma \otimes \R)$. 
    In particular, we have
    $\|\mathcal{P}_\ve f\|_\infty \to \|f\|_\infty$ as $\ve \to 0$ 
    for $f \in C_\infty(\Gamma \otimes \R)$,
    which means that the sequence 
    $\{(C_b(X \times \h_1(X_0,\R)), \mathcal{P}_\ve)\}_{\ve>0}$ 
    approximates the Banach space 
    $C_\infty(\Gamma \otimes \R)$ in the sense of Trotter (cf.~\cite{Trotter}). 

    Put $\ve_n=n^{-1/2}$ for $n \in \N$. 
    We take a sequence $\{N_n\}_{n=1}^\infty \subset \N$ such that
    $N_n \to \infty$ and $N_n^2\ve_n \to 0$.
    We note that $U_n:=\mathcal{L}_{n^{-1},B,\gamma_p}^{N_n}$ is contractive and hence
    $\sup_{n \in \N}\sup_{k \in \N}\|U_n^k\| \le 1$. 
    We also note that the closure of 
    $(-\mathcal{A}_B, C_c^\infty(\Gamma \otimes \R))$ generates 
    the strongly continuous contraction semigroup $(e^{-t\mathcal{A}_B})_{t \ge 0}$ 
    on $C_\infty(\Gamma \otimes \R)$ and $C_c^\infty(\Gamma \otimes \R)$
    is a core for the closure (cf.\ \cite[Theorem~2.5 in Chapter~8]{EK86}).

    For $n \in \N$, we put $\tau_n:=N_n\ve_n^2$, 
    $T_n:=\tau_n^{-1}\left(I-U_n\right)$, and $T:=\mathcal{A}_B$. 
    Lemma~\ref{Lem:generator_convergence} yields
        \begin{align*}
            \|T_n\mathcal{P}_{\ve_n} f-\mathcal{P}_{\ve_n}Tf\|_\infty
            &=\left\|\frac{1}{N_n\ve_n^2}
            \left(I-\mathcal{L}_{\ve_n^2,B,\gamma_p}^{N_n}\right)
            \mathcal{P}_{\ve_n}f-\mathcal{P}_{\ve_n}\mathcal{A}_Bf\right\|_\infty
            \to 0
        \end{align*}
    as $n \to \infty$ for $f \in C_c^\infty(\Gamma \otimes \R)$. 
    Hence, the Trotter approximation theorem (cf.~\cite[Theorem~5.3]{Trotter}) implies that, 
    if $\{k_n\}_{n=1}^\infty \subset \N \cup \{0\}$ satisfies
    $k_n\tau_n \to t$ as $n \to \infty$, 
    then it holds that
        \begin{equation}\label{Eq:Y1}
            \|U_n^{k_n}\mathcal{P}_{\ve_n}f - \mathcal{P}_{\ve_n}\mathsf{T}_t^Bf\|_\infty
            =\left\|\mathcal L_{\ve_n^2,B,\gamma_p}^{N_nk_n}
            \mathcal{P}_{\ve_n}f -\mathcal{P}_{\ve_n}\mathsf{T}_t^Bf\right\|_\infty
            \to 0
        \end{equation}
    as $n \to \infty$ for $f\in C_\infty(\Gamma \otimes \R)$.

    We now fix $t \ge 0$ and write
    $\lfloor nt\rfloor=N_nk_n+r_n$, where $0\le r_n<N_n$.
    Then, we see that 
        \[
            k_n\tau_n=\frac{N_nk_n}{n}
            =\frac{\lfloor nt \rfloor-r_n}{n} \to t,
        \]
    as $n \to \infty$ due to $r_n/n \le N_n/n \to 0$ as $n \to \infty$. 
    Hence, \eqref{Eq:Y1} holds true for this $k_n$. 
    On the other hand, since there exists $C>0$ independent of $n$ such that
        \[
            \left\|\ve_n\left\{\Psi(t(c),\z+r_n\gamma_p)
            -\Psi(x,\z)\right\}\right\|_{g_0}
            \le C r_n\ve_n \le CN_n \ve _n, \qquad c \in \Omega_{x, r_n}(X),
        \]
    we have 
        \begin{equation}\label{Eq:Y2}
            \left\|\mathcal{L}_{\ve_n^2,B,\gamma_p}^{r_n}
            \mathcal{P}_{\ve_n}f - \mathcal{P}_{\ve_n}f \right\|_\infty
            \le \sup_{\substack{\bm{x},\bm{x}' \in \Gamma \otimes \R \\
            \|\bm{x}-\bm{x}'\|_{g_0}\le C N_n\ve_n}} |f(\bm{x})-f(\bm{x}')| 
            \to 0
        \end{equation}
    as $n \to \infty$ by noting that $N_n\ve_n \to 0$ and that 
    $f \in C_\infty(\Gamma \otimes \R)$ is uniformly continuous. 
    By using \eqref{Eq:Y1}, \eqref{Eq:Y2}, and the contraction property of
    $\mathcal{L}_{\ve_n^2,B,\gamma_p}^{N_nk_n}$, we obtain
        \begin{align*}
            &\left\|\mathcal{L}_{\ve_n^2,B,\gamma_p}^{\lfloor nt\rfloor}
            \mathcal{P}_{\ve_n}f
            -\mathcal{P}_{\ve_n}\mathsf{T}_t^Bf \right\|_\infty \\
            &\le \left\|\mathcal{L}_{\ve_n^2,B,\gamma_p}^{N_nk_n}
            \left(\mathcal{L}_{\ve_n^2,B,\gamma_p}^{r_n}
            \mathcal{P}_{\ve_n}f
            -\mathcal{P}_{\ve_n}f\right)\right\|_\infty
            +\left\|\mathcal{L}_{\ve_n^2,B,\gamma_p}^{N_nk_n}
            \mathcal{P}_{\ve_n}f
            -\mathcal{P}_{\ve_n}\mathsf{T}_t^Bf \right\|_\infty \\
            &\le \left\|\mathcal{L}_{\ve_n^2,B,\gamma_p}^{r_n}
            \mathcal{P}_{\ve_n}f
            -\mathcal{P}_{\ve_n}f\right\|_\infty
            +\left\|\mathcal{L}_{\ve_n^2,B,\gamma_p}^{N_nk_n}
            \mathcal{P}_{\ve_n}f
            -\mathcal{P}_{\ve_n}\mathsf{T}_t^Bf \right\|_\infty
            \to 0
        \end{align*}
    as $n \to \infty$. 
    Since we have put $\ve_n=n^{-1/2}$, 
    this convergence is precisely \eqref{Eq:semigroup_convergence}. 
\end{proof}

\section{Proof of Theorem~\ref{Thm:process_convergence}}
\label{Sect:proof_main_result_2}

In order to show Theorem~\ref{Thm:process_convergence}, 
it is sufficient to show the convergence of the finite-dimensional
distributions of $\{\X^{(n),B}\}_{n=1}^\infty$ and 
the tightness of $\{\mathbf{P}_{x_*,\z_*}^{(n),B}\}_{n=1}^\infty$
(see e.g., \cite[Theorem~4.15]{KS}). 
Indeed, Theorem~\ref{Thm:semigroup_convergence} together with 
the Markov property of the state-dependent random walk implies 
the convergence of the finite-dimensional
distributions of $\{\X^{(n),B}\}_{n=1}^\infty$
(see e.g., \cite[Theorem~17.25]{Kallenberg}). 
Therefore, we need to prove the following. 

\begin{lm}\label{Lem:tightness}
    The sequence $\{\mathbf{P}_{x_*,\z_*}^{(n),B}\}_{n=1}^\infty$ is tight 
    in $C_{\bm{0}}^{0,\alpha}([0, T], \Gamma \otimes \R)$ for $\alpha \in (0,1/2)$. 
\end{lm}

\noindent
Let $T>0$ be fixed. The aim of this section is to establish 
the following moment estimate of 
the increment of $(\mathbf{X}_{t}^{(n),B})_{t \in [0, T]}$, 
which immediately implies 
Lemma~\ref{Lem:tightness} by the Kolmogorov continuity criterion.

\begin{lm}\label{Lem:Moment_estimate}
    For every $\beta \in \N$, 
    there exists a positive constant $ C=C(\beta, T) > 0 $ independent of $n$ such that
    \begin{equation*}\label{tight}
        \E_{x_*,\z_*}^{(n),B}\left[
        \left\|
        \mathbf{X}^{(n),B}_{t} - \mathbf{X}^{(n),B}_{s}
        \right\|_{g_0}^{2\beta}\right]
        \le C(t-s)^{\beta}, \qquad
        n \in \N, \,\, 0 \le s \le t \le T.
    \end{equation*}
\end{lm}

\begin{proof}
    For $c=(e_1, e_2, \dots) \in \Omega_{x_*}(X)$, we put
        \[
            \zeta_k^{(n)}(c)
            :=\frac{1}{\sqrt{n}}\Psi(w_k(c), \z_*+k\gamma_p),
            \qquad k=0,1,2,\ldots.
        \]
    We note $\zeta_0^{(n)}(c)=\bm{0}$ due to $\Psi(x_*,\z_*)=\mathbf{0}$. 
    For $c=(e_1, e_2, \dots) \in \Omega_{x_*}(X)$ and $k=0, 1, 2, \dots$, 
    it follows from \eqref{Eq:bounds} that
        \begin{equation}\label{Eq:N0}
            \|\zeta_{k+1}^{(n)}(c)-\zeta_k^{(n)}(c)\|_{g_0}
            =\frac{1}{\sqrt{n}}\|\ol{\dd \Phi_0}(e_{k+1})\|_{g_0}
            \le  \frac{C}{\sqrt{n}}. 
        \end{equation}
    This uniform bound leads to 
        \begin{equation}\label{Eq:N0.5}
            \E_{x_*, \z_*}^{(n),B}
            \left[\|\zeta_{k+1}^{(n)}-\zeta_k^{(n)}\|_{g_0}^{2\beta}
            \,\middle|\, \mathcal{F}_k \right](c)
            \le \frac{1}{n^\beta}\left\{\|\dd \Phi_0\|_\infty
            +\|\rho_\R(\gamma_p)\|_{g_0} \right\}^{2\beta} \le \frac{C}{n^\beta}
        \end{equation}
    for $c \in \Omega_{x_*}(X)$.   
    By recalling \eqref{Eq:def-F_x}, we obtain
        \begin{equation}\label{Eq:N1}
            \E_{x_*, \z_*}^{(n),B}
            \left[\zeta_{k+1}^{(n)}-\zeta_k^{(n)} \, \middle| \, \mathcal{F}_k\right](c)
            =\frac{1}{\sqrt{n}}F_{\pi(w_k)}\left(\frac{1}{\sqrt{n}} B\zeta_k^{(n)}(c)\right),
            \qquad c \in \Omega_{x_*}(X).
        \end{equation}
    Since $F_x \colon \Gamma \otimes \R \to \Gamma \otimes \R$ is 
    globally Lipschitz continuous uniformly in $x \in V_0$, 
    \eqref{Eq:N1} gives
        \begin{equation}\label{Eq:N2}
            \left\|\E_{x_*, \z_*}^{(n),B}
            \left[\zeta_{k+1}^{(n)}-\zeta_k^{(n)} \, \middle| \, \mathcal{F}_k\right](c)
            \right\|_{g_0}
            \le \frac{1}{\sqrt{n}} C \left\|\frac{1}{\sqrt{n}}B\zeta_k^{(n)}(c)\right\|_{g_0}  
            \le \frac{C}{n}\|\zeta_k^{(n)}(c)\|_{g_0}
        \end{equation}
    for $c \in \Omega_{x_*}(X)$. 
    Furthermore, we decompose the random variable $\zeta_k^{(n)}$ as 
        \begin{align*}
            \zeta_k^{(n)}(c)
            &=\sum_{j=0}^{k-1}\left\{ \zeta_{j+1}^{(n)}(c) - \zeta_j^{(n)}(c) - 
            \E_{x_*, \z_*}^{(n),B}\left[\zeta_{j+1}^{(n)} - \zeta_j^{(n)} \, 
            \middle| \, \mathcal{F}_j\right](c)\right\} \nn \\
            &\quad +\sum_{j=0}^{k-1}\E_{x_*, \z_*}^{(n),B}\left[\zeta_{j+1}^{(n)} 
            - \zeta_j^{(n)} \, \middle| \, \mathcal{F}_j\right](c) \nn \\
            &=: M_k^{(n)}(c)+A_k^{(n)}(c), \qquad k \in \N, \, c \in \Omega_{x_*}(X).
            \label{Eq:N3}
        \end{align*}
    Then, we see that $\{M_k^{(n)}\}_{k=1}^\infty$ is a $\Gamma \otimes \R$-valued
    $\{\mathcal{F}_k\}$-martingale.  
    
    Let $0 \le k \le l \le \lfloor nT \rfloor$. 
    We show that, for $T>0$ and $\beta \in \mathbb N$, there exists a positive constant
    $C=C(\beta, T)>0$ independent of $n,k$, and $l$ such that
        \begin{equation}\label{Eq:N4}
            \E_{x_*,\z_*}^{(n), B}
            \left[\|\zeta_l^{(n)}-\zeta_k^{(n)}\|_{g_0}^{2\beta}\right]
            \le C \left(\frac{l-k}{n}\right)^{\beta}.
        \end{equation}

    We apply the Burkholder--Davis--Gundy inequality to the martingale 
    $\{M_k^{(n)}\}_{k=1}^\infty$, and use the Jensen inequality, \eqref{Eq:N0} and \eqref{Eq:N0.5} to obtain
        \begin{align}\label{Eq:N5}
            &\E_{x_*,\z_*}^{(n), B}
            \left[\|M_l^{(n)}-M_k^{(n)}\|_{g_0}^{2\beta}\right]  \nn \\
            &\le C \E_{x_*,\z_*}^{(n), B}
            \left[\left\{\sum_{j=k}^{l-1}
            \left\|\zeta_{j+1}^{(n)} - \zeta_j^{(n)} - 
            \E_{x_*, \z_*}^{(n),B}\left[\zeta_{j+1}^{(n)} - \zeta_j^{(n)} \, 
            \middle| \, \mathcal{F}_j\right]\right\|_{g_0}^2 \right\}^{\beta} \right] \nn \\
            &\le C \E_{x_*,\z_*}^{(n), B}
            \left[\left\{\sum_{j=k}^{l-1}
            \|\zeta_{j+1}^{(n)} - \zeta_j^{(n)}\|_{g_0}^2 + \sum_{j=k}^{l-1}
            \E_{x_*, \z_*}^{(n),B}\left[\|\zeta_{j+1}^{(n)} - \zeta_j^{(n)}\|_{g_0}^2 \, 
            \middle| \, \mathcal{F}_j\right] \right\}^{\beta} \right] \nn \\
            &\le C\left(\frac{l-k}{n}\right)^{\beta}.
        \end{align}
    On the other hand, for $0\le r \le \lfloor nT\rfloor$, 
    \eqref{Eq:N5} with $l=r$ and $k=0$, and \eqref{Eq:N2} yield
        \begin{align*}
            \E_{x_*, \z_*}^{(n),B}
            \left[\|\zeta_r^{(n)}\|_{g_0}^{2\beta}\right]
            &\le C\E_{x_*, \z_*}^{(n),B}
            \left[\|M_r^{(n)}\|_{g_0}^{2\beta}\right]
            +C\E_{x_*, \z_*}^{(n),B}
            \left[\|A_r^{(n)}\|_{g_0}^{2\beta}\right] \nn \\
            &\le C\left(\frac{r}{n}\right)^{\beta} 
            + \frac{C}{n^{2\beta}}\E_{x_*, \z_*}^{(n),B}
            \left[\left(\sum_{j=0}^{r-1}\|\zeta_j^{(n)}\|_{g_0} \right)^{2\beta}\right] \nn \\
            &\le C + \frac{C}{n}\sum_{j=0}^{r-1}\E_{x_*, \z_*}^{(n),B}
            \left[\|\zeta_j^{(n)}\|_{g_0}^{2\beta} \right]. 
        \end{align*}
    Then, the discrete Gronwall lemma implies
        \begin{equation*}
                \max_{0 \le j \le \lfloor nT\rfloor}
                \E_{x_*, \z_*}^{(n),B}\left[\|\zeta_j^{(n)}\|_{g_0}^{2\beta} \right] \le C. 
        \end{equation*}
    This estimate together with \eqref{Eq:N2} leads to
        \begin{align}\label{Eq:N6}
            \E_{x_*, \z_*}^{(n),B}
            \left[\|A_l^{(n)}-A_k^{(n)}\|_{g_0}^{2\beta}\right]
            &=\E_{x_*, \z_*}^{(n),B}
            \left[\left\|\sum_{j=k}^{l-1}\E_{x_*, \z_*}^{(n),B}\left[\zeta_{j+1}^{(n)} 
            - \zeta_j^{(n)} \, \middle| \, \mathcal{F}_j\right]\right\|_{g_0}^{2\beta}\right] \nn \\
            &\le C\left(\frac{l-k}{n}\right)^{2\beta-1} 
            \frac{1}{n}\sum_{j=k}^{l-1}
            \E_{x_*, \z_*}^{(n),B}
            \left[\|\zeta_j^{(n)}\|_{g_0}^{2\beta}\right] \nn \\
            &\le C \left(\frac{l-k}{n}\right)^{2\beta} \le C \left(\frac{l-k}{n}\right)^{\beta},
        \end{align}
    where we used $\{(l-k)/n\}^\beta \le T^\beta \le C$ for the final line.
    By combining \eqref{Eq:N5} and \eqref{Eq:N6}, we obtain \eqref{Eq:N4}.

    If $|t-s|\le 1/n$, and $s$ and $t$ belong to the same interval $[k/n,(k+1)/n]$, then
        \[
            \|\mathbf{X}_t^{(n),B}-\mathbf{X}_s^{(n),B}\|_{g_0}
            =n|t-s|\|\zeta_{k+1}^{(n)}-\zeta_k^{(n)}\|_{g_0}  
            \le C\sqrt{n}|t-s|.
        \]
    If $|t-s|\le 1/n$, and $s$ and $t$ do not belong to the same interval, 
    then there exists $k \in \{1, 2, \dots, \lfloor nT\rfloor\}$ 
    such that $k/n \in (s,t)$ and 
        \begin{align*}
            \|\mathbf{X}_t^{(n),B}-\mathbf{X}_s^{(n),B}\|_{g_0}
            &\le \|\mathbf{X}_t^{(n),B}-\mathbf{X}_{k/n}^{(n),B}\|_{g_0}
            + \|\mathbf{X}_{k/n}^{(n),B}-\mathbf{X}_s^{(n),B}\|_{g_0} \\
            &\le C\sqrt n\left(t-\frac{k}{n}\right) + C\sqrt n\left(\frac{k}{n}-s\right) 
            = C\sqrt n|t-s|.
        \end{align*}
    Thus, we obtain
        \[
            \E_{x_*, \z_*}^{(n),B}
            \left[\|\mathbf{X}_t^{(n),B} - \mathbf{X}_s^{(n),B}\|_{g_0}^{2\beta}\right]
            \le C n^{\beta}|t-s|^{2\beta} \le C|t-s|^{\beta}
        \]
    whenever $|t-s|\le 1/n$. 
    On the other hand, if $|t-s|>1/n$, we can put
    $k=\lfloor ns\rfloor$ and 
    $l=\lfloor nt\rfloor$.
    Then, we obtain from \eqref{Eq:N4} that
        \begin{align*}
            &\E_{x_*, \z_*}^{(n),B}
            \left[\|\mathbf{X}_t^{(n),B} - \mathbf{X}_s^{(n),B}\|_{g_0}^{2\beta} \right] \\
            &\le C \E_{x_*, \z_*}^{(n),B}
            \left[\|\zeta_l^{(n)}-\zeta_k^{(n)}\|_{g_0}^{2\beta}\right]
            +Cn\beta \left(s-\frac{k}{n}\right)^{2\beta} 
            +Cn^\beta\left(t-\frac{l}{n}\right)^{2\beta} \\
            &\le C\left(\frac{l-k}{n}\right)^{\beta} + \frac{C}{n^{\beta}} 
            \le C|t-s|^\beta,
        \end{align*}
    where we used $|t-s|>1/n$ and 
        \[
            \frac{l-k}{n}=\frac{\lfloor nt \rfloor - \lfloor ns\rfloor}{n}
            \le|t-s|+\frac{1}{n}
            \le 2|t-s|
        \]
    for the final line. 
    Therefore, we have obtained the desired moment estimate. 
\end{proof}

We now give the proof of Lemma~\ref{Lem:tightness}. 

\begin{proof}[Proof of Lemma~{\rm \ref{Lem:tightness}}]
    Fix $\alpha\in(0,1/2)$. We take $\beta\in\N$ and $\eta$ so that 
    $\alpha<\eta<(\beta-1)/(2\beta)$.
    It then follows from Lemma~\ref{Lem:Moment_estimate} and the Kolmogorov criterion that
        \[
            \sup_{n\in\N}
            \E_{x_*,\z_*}^{(n),B}
            \left[\|\mathbf X^{(n),B}\|_{\eta,T}^{2\beta}\right]
            \le C_{\beta,\eta,T}<\infty.
        \]
    For $R>0$, we put
        \[
            K_R:=\left\{
                \omega\in C_{\bm0}^{\eta}([0,T],\Gamma\otimes\R):
                \|\omega\|_{\eta,T}\le R
            \right\}.
        \]
    Since $\eta>\alpha$, every $\omega\in K_R$ satisfies
        \[
            \sup_{\substack{0\le s<t\le T\\t-s\le\delta}}
            \frac{\|\omega_t-\omega_s\|_{g_0}}{|t-s|^\alpha}
            \le R\delta^{\eta-\alpha} \to 0
        \]
    as $\delta \to 0$. 
    Thus, we have $K_R\subset C_{\bm0}^{0,\alpha}([0,T],\Gamma\otimes\R)$.
    In view of the Arzel\`a--Ascoli theorem, $K_R$ is compact in this
    space. Hence, Markov's inequality implies
        \[
            \sup_{n\in\N}\mathbf P_{x_*,\z_*}^{(n),B}(K_R^c)
            \le\frac{C_{\beta,\eta,T}}{R^{2\beta}}
            \to 0
        \]
    as $R \to \infty$, which concludes the desired tightness. 
\end{proof}

We are now in a position to give the proof of Theorem~\ref{Thm:process_convergence}. 

\begin{proof}[Proof of Theorem~{\rm\ref{Thm:process_convergence}}]
    The convergence of the finite-dimensional distributions of 
    the interpolated process $(\mathbf{X}_t^{(n), B})_{t \in [0, T]}$ 
    follows from Theorem~\ref{Thm:semigroup_convergence} 
    and the Markov property of the state-dependent random walk 
    as already mentioned.  
    From this convergence and Lemma~\ref{Lem:tightness}, 
    we conclude the desired weak convergence in 
    $C^{0,\alpha}_{\bm{0}}([0,T],\Gamma \otimes \R)$.
\end{proof}

\section{Proof of Theorems~\ref{Thm:semigroup_convergence2}
and~\ref{Thm:process_convergence2}}
\label{Sect:proof_extensions}

In this section, we explain how the proofs of
Theorems~\ref{Thm:semigroup_convergence} and
\ref{Thm:process_convergence} are modified in the vertex-dependent case. 
We first check that the statement of Lemma~\ref{Lem:twisted_expectation} is still valid
even in the vertex-dependent case. 
Namely, for fixed $R>0$, we obtain
    \begin{align*}
        \sum_{e\in E_x}p^{\mathscr{B}}_{\ve^2}(x,\z,e)\ol{\dd \Phi_0}(e)
        &=-\ve Q_{\Phi_0}(x)B_{\pi(x)}\{\ve\Psi(x,\z)\}+O(\ve^2), \\
        \sum_{e\in E_x}p^{\mathscr{B}}_{\ve^2}(x,z,e)
        \ol{\dd \Phi_0}(e)\otimes\ol{\dd \Phi_0}(e)
        &=Q_{\Phi_0}(x)+O(\ve),
    \end{align*}
uniformly in $(x, \z) \in V \times \h_1(X_0,\R)$ with
$\|\ve\Psi(x,\z)\|_{g_0}\le R$. 
Indeed, these follow from the same Taylor expansion as in
Lemma~\ref{Lem:twisted_expectation} with the replacement of $B$ with $B_{\pi(x)}$.  
Note that the remainder estimates are also uniform because of the finiteness of $V_0$. 

We next prove the analogue of Lemma~\ref{Lem:generator_convergence}.
Namely, 
for $f \in C_c^\infty(\Gamma \otimes \R)$, we have
    \[
        \left\|\frac{1}{N\ve^2}\left(I-\mathcal{L}_{\ve^2,\mathscr{B},\gamma_p}^N\right)
        \mathcal{P}_\ve f
        -\mathcal{P}_\ve\mathcal{A}_{\mathscr{B}}f \right\|_\infty \to 0
    \]
as $N \to \infty$, $\ve \to 0$ and $N^2\ve \to 0$.  
The only difference from the proof of Lemma~\ref{Lem:generator_convergence} 
appears in the term $I_N^{(1)}(x,\z)$ in \eqref{Eq:E2}.  
Indeed, we put 
$g(\bm{u})=Q_{\Phi_0}(\bm{u})B_{\bm{u}}$. 
By the same calculation as in the proof of Lemma~\ref{Lem:generator_convergence},
the first-order term becomes
    \begin{align*}
            &-\sum_{i=1}^d \frac{\del f}{\del x_i}\big(\ve\Psi(x,\z)\big)
            \left[\left\{\frac{1}{N}
            \sum_{k=0}^{N-1}(L^k g)(\pi(x))\right\}
            \big(\ve\Psi(x,\z)\big)\right]_i+O(N\ve)\nn \\
            &=-\sum_{i=1}^d \frac{\del f}{\del x_i}\big(\ve\Psi(x,\z)\big)
            \left(B_{\Phi_0}\big(\ve\Psi(x,\z)\big)\right)_i
            + O\left(\frac{1}{N}\right)+O(N\ve)
    \end{align*}
as $N \to \infty$, $\ve \to 0$ and $N^2\ve \to 0$,  
which leads to
    \[
        \frac{1}{N\ve^2}
        \left(\mathcal{L}_{\ve^2,\mathscr{B},\gamma_p}^N-I\right)
        \mathcal{P}_\ve f
        =-\mathcal{P}_\ve\mathcal{A}_{\mathscr{B}}f
        +O\left(\frac{1}{N}\right)+O(N^2\ve)
    \]
as $N \to \infty$, $\ve \to 0$ and $N^2\ve \to 0$. 
The proof of Theorem~\ref{Thm:semigroup_convergence2} is now identical
to that of Theorem~\ref{Thm:semigroup_convergence}.  

It remains to prove Theorem~\ref{Thm:process_convergence2}. 
The essential part of the proof is to show the analogue of 
Lemma~\ref{Lem:Moment_estimate}. 
Recall that, in the proof of
Lemma~\ref{Lem:Moment_estimate}, the only place where the matrix $B$
is used is the estimate \eqref{Eq:N2}. 
In the present setting, we have
    \[
        \E_{x_*, \z_*}^{(n), \mathscr{B}}
        \left[ \zeta_{k+1}^{(n)}-\zeta_k^{(n)} \,
        \middle|\, \mathcal{F}_k\right](c)
        =\frac{1}{\sqrt n}F_{\pi(w_k)}
        \left(\frac{1}{\sqrt n}B_{\pi(w_k)}\zeta_k^{(n)}(c)\right),
        \qquad c \in \Omega_{x_*}(X). 
    \]
Since $V_0$ is finite and $F_x$ is globally Lipschitz uniformly in
$x\in V_0$, we still have
        \begin{equation*}
            \left\|\E_{x_*, \z_*}^{(n),\mathscr{B}}
            \left[\zeta_{k+1}^{(n)}-\zeta_k^{(n)} \, 
            \middle| \, \mathcal{F}_k\right](c)
            \right\|_{g_0}
            \le \frac{1}{\sqrt{n}} C 
            \left\|\frac{1}{\sqrt{n}}B_{\pi(w_k)}\zeta_k^{(n)}(c)\right\|_{g_0}  
            \le \frac{C}{n}\|\zeta_k^{(n)}(c)\|_{g_0}
        \end{equation*}
for $c \in \Omega_{x_*}(X)$. 
Therefore, subsequent estimates are the same as in Lemma~\ref{Lem:Moment_estimate}. 
Hence, the sequence 
$\{\mathbf{P}^{(n),\mathscr{B}}_{x_*,\z_*}\}_{n=1}^\infty$ is tight in
$C^{0,\alpha}_{\bm{0}}([0,T],\Gamma \otimes \R)$ for $\alpha\in(0,1/2)$.
By combining the tightness with the convergence of finite-dimensional
distributions, we obtain the desired weak convergence. 
This completes the proof of Theorem~\ref{Thm:process_convergence2}.

\section{Convergence of invariant measures of state-dependent random walks}
\label{Sect:invariant-measures}

In this section, we give the proof of Theorem~\ref{Thm:main-invariant-measures}.
Furthermore, in the $m$-symmetric case, 
we also give an explicit Gibbs-type formula for reversible invariant measures
on $V$.
Throughout this section, we assume that $B$ is symmetric and positive
definite with respect to $g_0$.
For Subsections~\ref{Eq:lyapunov-subsection}--\ref{Eq:convergence-subsection},
we additionally assume the uniform non-degeneracy condition \eqref{Eq:uniform-nondegeneracy}. 
For a function $f$ on $\Gamma\otimes\R$, 
we write $\widetilde{f}(x,\bm{y})=f(\bm{y})$ for $x \in V_0$.

\subsection{An estimate of the Lyapunov function}
\label{Eq:lyapunov-subsection}

For $x \in V_0$, we recall the function $F_x \colon \Gamma \otimes \R \to \Gamma \otimes \R$ 
defined by \eqref{Eq:def-F_x}. 
We note that $F_x(\bm{0})=\bm{0}$ by the modified harmonicity of $\Phi_0$. 
Moreover, the Fr\'echet derivative $DF_x$ given by \eqref{Eq:def-DF_x} 
is self-adjoint and
non-positive. 

\begin{lm}\label{Eq:global-dissipativity}
    Assume \eqref{Eq:uniform-nondegeneracy}. 
    Then, there exists a constant $c_0>0$ such that
        \begin{equation}
            -\langle \bm{y},F_x(\bm{y})\rangle_{g_0}
            \ge c_0 \min\left\{
            \|\bm{y}\|_{g_0}^2, \|\bm{y}\|_{g_0}\right\}
            \label{Eq:global-dissipativity-estimate}
        \end{equation}
    for every $x\in V_0$ and $\bm{y}\in\Gamma\otimes\R$.
\end{lm}

\begin{proof}
    Since it holds that 
    $-DF_x(\bm{0})=Q_{\Phi_0}(x)\ge\kappa I_{\Gamma \otimes\R}$ 
    by \eqref{Eq:uniform-nondegeneracy} and \eqref{Eq:def-DF_x}, 
    and $V_0$ is finite, 
    there exists $r_0>0$ such that 
    $-DF_x(\bm{y})\ge(\kappa/2)I_{\Gamma\otimes\R}$ 
    for $\|\bm{y}\|_{g_0}\le r_0$ uniformly for $x \in V_0$. 
    Hence, we obtain 
        \begin{align*}
            -\la\bm{y},F_x(\bm{y})\ra_{g_0}
            =\int_0^1\la-DF_x(s\bm{y})\bm{y},\bm{y}\ra_{g_0}\,\dd s
            \ge\frac\kappa2\|\bm{y}\|_{g_0}^2
            \min\left\{1, \frac{r_0}{\|\bm{y}\|_{g_0}}\right\}
        \end{align*}
    for $\bm{y}\ne\bm{0}$.
    By taking $c_0=(\kappa/2)\min\{1,r_0\}$, we have proved
    \eqref{Eq:global-dissipativity-estimate}. 
    The case $\bm{y}=\bm{0}$ is immediate.
\end{proof}

We introduce the \emph{Lyapunov function} by
    \begin{equation}
        V_B(\bm{y})
        :=\langle B\bm{y},\bm{y}\rangle_{g_0}, \qquad \bm{y} \in \Gamma \otimes \R,
        \label{Eq:Lyapunov-function}
    \end{equation}
and its lift to $V_0 \times (\Gamma \otimes \R)$ is denoted by
$\widetilde{V}_B(x,\bm{y}):=V_B(\bm{y})$.
Since $B$ is symmetric and positive definite, there exist constants
$0<\lambda_-\le\lambda_+$ such that
    \begin{equation}\label{Eq:VB-norm-equivalence}
        \lambda_-\|\bm{y}\|_{g_0}^2
        \le V_B(\bm{y})
        \le \lambda_+\|\bm{y}\|_{g_0}^2.
    \end{equation}
Then, we have the following. 

\begin{pr}\label{Eq:Lyapunov-drift}
    There exist constants $c,C>0$, independent of $n$, such that
    \begin{equation}\label{Eq:Lyapunov-drift-estimate}
        n\{(K_n\widetilde{V}_B)(x,\bm{y})-\widetilde{V}_B(x,\bm{y})\}
        \le C-c\min\left\{\|\bm{y}\|_{g_0}^2,
        \sqrt{n}\|\bm{y}\|_{g_0}\right\}
    \end{equation}
    for $n\in\mathbb{N}$ and $(x,\bm{y})\in V_0 \times (\Gamma \otimes \R)$.
\end{pr}

\begin{proof}
    For $x \in V_0$ and $e\in(E_0)_x$, we have
        \[
            V_B\left(\bm{y}+\ve_n\ol{\dd \Phi_0}(e)\right)-V_B(\bm{y})
            =2\ve_n\langle B\bm{y},\ol{\dd \Phi_0}(e)\rangle_{g_0}
            +\ve_n^2 \langle B\ol{\dd \Phi_0}(e),\ol{\dd \Phi_0}(e)\rangle_{g_0},
        \]
    which gives
        \begin{align*}
            &n\{(K_n\widetilde{V}_B)(x,\bm{y})-\widetilde{V}_B(x,\bm{y})\} \nn \\
            &=2\sqrt{n}\left\langle B\bm{y},
            F_x\left(\frac{B\bm{y}}{\sqrt{n}}\right)\right\rangle_{g_0}
            +\sum_{e\in(E_0)_x} p_n^B(x,\bm{y},e)
            \langle B\ol{\dd \Phi_0}(e),\ol{\dd \Phi_0}(e)\rangle_{g_0}.
        \end{align*}
    Since both $V_0$ and $E_0$ are finite, 
    the second term on the right-hand
    side is bounded uniformly in $n \in \N$, $x \in V_0$, and 
    $\bm{y} \in \Gamma \otimes \R$.
    Therefore, it follows from Lemma~\ref{Eq:global-dissipativity} that 
        \begin{align*}
                n\{(K_n\widetilde{V}_B)(x,\bm{y})-\widetilde{V}_B(x,\bm{y})\}
                &\le C- c_1n \min\left\{\left\|\frac{B\bm{y}}{\sqrt{n}}\right\|_{g_0}^2,
                \left\|\frac{B\bm{y}}{\sqrt{n}}\right\|_{g_0} \right\} \\
                &=C-c_1\min\left\{\|B\bm{y}\|_{g_0}^2,
                \sqrt{n}\|B\bm{y}\|_{g_0}\right\}.
        \end{align*}
    Since $B$ is positive definite, there exists $c_2>0$ such that
    $\|B\bm{y}\|_{g_0}\ge c_2\|\bm{y}\|_{g_0}$.
    Hence, \eqref{Eq:Lyapunov-drift-estimate} 
    follows after changing the constant $c$.
\end{proof}

\subsection{Existence and tightness of invariant measures}

We construct the invariant probability measures for the Markov operator 
$K_n$ on $V_0 \times (\Gamma \otimes \R)$. 

\begin{pr}\label{Prop:existence-invariant-measures}
    For $n\in\mathbb{N}$, the Markov operator $K_n$ admits an
    invariant probability measure on $V_0 \times (\Gamma \otimes \R)$.
    Moreover, such an invariant probability measure $\nu_n$ satisfies
        \begin{equation}\label{Eq:uniform-invariant-moment}
            \int_{V_0 \times (\Gamma \otimes \R)}
            \min\left\{\|\bm{y}\|_{g_0}^2,
            \sqrt{n}\|\bm{y}\|_{g_0}\right\}\,\nu_n(\dd x,\dd \bm{y})
            \le C,
        \end{equation}
    where $C$ is independent of $n$ and the choice of $\nu_n$. 
    In particular, any such sequence $\{\nu_n\}_{n=1}^\infty$ is tight.
\end{pr}

\begin{proof}
    For $n\in\N$, we put
        \[
            H_n(\bm{y})
            :=\min\left\{\|\bm{y}\|_{g_0}^2,
            \sqrt n\|\bm{y}\|_{g_0}\right\}.
        \]
    By Proposition~\ref{Eq:Lyapunov-drift}, 
    there exist constants $C_0,c_0>0$ independent of $n$ such that
        \[
            (K_n\widetilde{V}_B)(x,\bm{y})-\widetilde{V}_B(x,\bm{y})
            \le \frac{C_0}{n} - \frac{c_0}{n}H_n(\bm{y}).
        \]
    
    \medskip
    \noindent
    \textbf{Step~1}. 
    We fix $n\in\N$ and a reference point
    $\eta_0=(x_0,\bm{y}_0)\in V_0\times(\Gamma\otimes\R)$.
    Let $Y_k^{(n)}$ denote the spatial component of the Markov chain
    with transition kernel $K_n$ starting from $\eta_0$.
    We define
        \[
            \Lambda_M^{(n)}
            :=\frac{1}{M}\sum_{k=0}^{M-1}\delta_{\eta_0}K_n^k,
            \qquad M\in\N,
        \]
    where $\delta_{\eta_0}K_n^k$ denotes the $k$-step law of the Markov chain
    with initial law $\delta_{\eta_0}$.
    Note that $V_B(Y_k^{(n)})$ and $H_n(Y_k^{(n)})$ are integrable
    for $k \in \N$.
    By using the Markov property, we obtain
        \[
            \E_{\eta_0}\left[V_B(Y_M^{(n)})\right] -V_B(\bm{y}_0)
            \le \frac{C_0M}{n}
            -\frac{c_0}{n}\sum_{k=0}^{M-1}
            \E_{\eta_0}\left[H_n(Y_k^{(n)})\right].
        \]
    Since $V_B$ is non-negative, it follows that
        \begin{align}
            \int_{V_0\times(\Gamma\otimes\R)} H_n(\bm{y})\,
            \Lambda_M^{(n)}(\dd x,\dd\bm{y})
            &=\frac{1}{M}\sum_{k=0}^{M-1}
            \E_{\eta_0}\left[H_n(Y_k^{(n)})\right] 
            \le \frac{C_0}{c_0}+\frac{nV_B(\bm{y}_0)}{c_0M}
            \label{Eq:Cesaro-moment-bound}
        \end{align}
    for $M \in \N$. 
    In particular, we obtain
        \[
            \sup_{M\in\N}\int_{V_0\times(\Gamma\otimes\R)}
            H_n(\bm{y})\,\Lambda_M^{(n)}(\dd x,\dd\bm{y})
            \le \frac{C_0+nV_B(\bm{y}_0)}{c_0} <\infty, 
            \qquad n \in \N.
        \]    
    For $R>0$, we set
    $K_{n,R}:=V_0\times
    \left\{\bm{y}\in\Gamma\otimes\R \mid H_n(\bm{y})\le R\right\}$.
    Since $V_0$ is finite, $H_n$ is continuous, and
    $H_n(\bm{y})\to\infty$ as $\|\bm{y}\|_{g_0}\to\infty$,
    the set $K_{n,R}$ is compact.
    Moreover, Markov's inequality gives
        \[
            \sup_{M\in\N}\Lambda_M^{(n)}(K_{n,R}^{c})
            \le \frac{C_0+nV_B(\bm{y}_0)}{c_0R} \to 0
        \]
    as $R \to \infty$, which implies that $\{\Lambda_M^{(n)}\}_{M\in\N}$ is tight.
    By Prokhorov's theorem, there exist a subsequence
    $\{M_j\}_{j\in\N}$ with $M_j\to\infty$ and a probability
    measure $\nu_n$ on $V_0\times(\Gamma\otimes\R)$ such that
    $\Lambda_{M_j}^{(n)} \Longrightarrow \nu_n$ as $j \to \infty$. 
    
    \medskip
    \noindent
    \textbf{Step~2}.
    We first note that
        \[
            \Lambda_M^{(n)}K_n-\Lambda_M^{(n)}
            =\frac{1}{M}\left(\delta_{\eta_0}K_n^M-\delta_{\eta_0}\right),
            \qquad M \in \N.
        \]
    Hence, for $M \in \N$ and $f\in C_b(V_0\times(\Gamma\otimes\R))$, 
    we have 
        \begin{align*}
            \left|\int_{V_0\times(\Gamma\otimes\R)}(K_nf-f)(x,\bm{y})\,
            \Lambda_M^{(n)}(\dd x,\dd\bm{y})\right|
            =\frac{1}{M}\left|K_n^Mf(\eta_0)-f(\eta_0)\right|
            \le \frac{2\|f\|_\infty}{M}.
        \end{align*}
    We note that $K_nf\in C_b(V_0\times(\Gamma\otimes\R))$
    for $f\in C_b(V_0\times(\Gamma\otimes\R))$
    since $V_0$ is finite. 
    By passing to the limit as $j \to \infty$ along $M=M_j$,
    we obtain
        \[
            \int_{V_0\times(\Gamma\otimes\R)}
            K_nf(x,\bm{y})\,\nu_n(\dd x,\dd\bm{y})
            =\int_{V_0\times(\Gamma\otimes\R)}
            f(x,\bm{y})\,\nu_n(\dd x,\dd\bm{y}),
        \]
    which implies $\nu_nK_n=\nu_n$.
    
    \medskip
    \noindent
    \textbf{Step~3}. 
    Let $\nu_n$ be an arbitrary invariant probability measure.
    We do not assume that $\widetilde{V}_B$ is integrable with respect to $\nu_n$.
    For $R>0$, we define 
        \[
            \widetilde{V}_{B,R}(x,\bm{y})
            :=\min\{\widetilde{V}_B(x,\bm{y}),R\}.
        \]
    Hence, we have $\widetilde{V}_{B,R}=\widetilde{V}_B$, 
    $K_n\widetilde{V}_{B,R}\le K_n\widetilde{V}_B$, and 
        \[
            K_n\widetilde{V}_{B,R}(x,\bm{y})
            -\widetilde{V}_{B,R}(x,\bm{y})
            \le K_n\widetilde{V}_B(x,\bm{y})-\widetilde{V}_B(x,\bm{y})
            \le \frac{C_0}{n}-\frac{c_0}{n}H_n(\bm{y})
        \]
    on the set $\{\widetilde{V}_B\le R\}$, while  
    we have $\widetilde{V}_{B,R}=R$, 
    $K_n\widetilde{V}_{B,R}\le R$, and
        \[
            K_n\widetilde{V}_{B,R}(x,\bm{y})
            -\widetilde{V}_{B,R}(x,\bm{y})
            \le 0
        \]
    on the set $\{\widetilde{V}_B> R\}$.
    By the positive definiteness of $B$, the set
    $\{\widetilde{V}_B\le R\}$ is compact, and $H_n$ is bounded on this set.
    We may therefore integrate these inequalities with respect to $\nu_n$.
    Since $\widetilde{V}_{B,R}$ is bounded and $\nu_n$ is invariant,
    we obtain
        \begin{align*}
            0&=\int_{V_0\times(\Gamma\otimes\R)}
            \left(K_n\widetilde{V}_{B,R}-\widetilde{V}_{B,R}\right)(x,\bm{y})\,
            \nu_n(\dd x,\dd\bm{y})\\
            &\le \frac{C_0}{n}\nu_n\left(\{\widetilde{V}_B\le R\}\right)
            - \frac{c_0}{n}\int_{\{\widetilde{V}_B\le R\}}
            H_n(\bm{y})\,\nu_n(\dd x,\dd\bm{y}),
        \end{align*}
    which gives
        \[
            \int_{\{\widetilde{V}_B\le R\}} H_n(\bm{y})\,\nu_n(\dd x,\dd\bm{y})
            \le \frac{C_0}{c_0} \nu_n\left(\{\widetilde{V}_B\le R\}\right)
            \le \frac{C_0}{c_0}.
        \]
    By letting $R\to\infty$ and applying the monotone convergence theorem,
    we obtain \eqref{Eq:uniform-invariant-moment} with $C=C_0/c_0$.
    
    \medskip
    \noindent
    \textbf{Step~4}.
    We have
        \[
            H_n(\bm{y})
            \ge \min\left\{ \|\bm{y}\|_{g_0}^2, \|\bm{y}\|_{g_0} \right\}.
        \]
    In particular, if $\|\bm{y}\|_{g_0}>R\ge1$, then we have 
    $H_n(\bm{y})\ge\|\bm{y}\|_{g_0}>R$.
    Thus, every invariant probability measure $\nu_n$ satisfies
        \[
            \nu_n\left(V_0\times\{\bm{y}:\|\bm{y}\|_{g_0}>R\}\right)
            \le \frac{1}{R}\int_{V_0\times(\Gamma\otimes\R)}
            H_n(\bm{y})\,\nu_n(\dd x,\dd\bm{y})
            \le \frac{C_0}{c_0R},
            \qquad R\ge1.
        \]
    Since $V_0\times\{\bm{y}:\|\bm{y}\|_{g_0}\le R\}$ is compact
    and the above estimate is uniform in $n$ and in the choice
    of $\nu_n$, any sequence of such invariant probability measures
    $\{\nu_n\}_{n=1}^\infty$ is tight.
\end{proof}

\subsection{Convergence to the Gaussian invariant measure}
\label{Eq:convergence-subsection}

We identify the joint weak limit of the invariant probability measures 
$\{\nu_n\}_{n=1}^\infty$ and that of their spatial marginals on $\Gamma\otimes\R$.
Recall that $\mu_B$ is the unique invariant probability measure of 
the limiting Ornstein--Uhlenbeck process obtained in Theorem~\ref{Thm:process_convergence}.

\begin{tm}\label{Thm:thm-convergence-invariant-measures}
Under the assumptions of Theorem~{\rm \ref{Thm:main-invariant-measures}}, 
let $\nu_n$ be any invariant probability measure for $K_n$, $n\in\N$. 
Then, we have  $\nu_n\Longrightarrow m\otimes\mu_B$ as $n\to\infty$.
\end{tm}

\begin{proof}
    Let $\{n_j\}_{j=1}^\infty$ be a subsequence with
    $n_j\to\infty$ as $j\to\infty$.
    By Proposition~\ref{Prop:existence-invariant-measures} and Prokhorov's theorem, 
    we may assume that $\nu_{n_j}\Longrightarrow\nu$ as $j\to\infty$
    for some probability measure $\nu$ on $V_0\times(\Gamma\otimes\R)$.
    Since the projection onto $\Gamma\otimes\R$ is continuous,
    we also have
    $\ol\nu_{n_j}\Longrightarrow \ol{\nu}$ as $j\to\infty$.
    We show that $\nu=m\otimes\mu_B$.
    
    \medskip
    \noindent
    \textbf{Step~1}.
    We fix $t>0$ and $f\in C_\infty(\Gamma\otimes\R)$.
    Since $\nu_n$ is invariant under $K_n$, it is also invariant
    under $K_n^{\lfloor nt\rfloor}$.
    Hence, we have 
        \begin{equation}\label{Eq:discrete-invariance-iterate}
            \int_{V_0\times(\Gamma\otimes\R)}
            K_n^{\lfloor nt\rfloor}\widetilde{f}(x,\bm{y})\, \nu_n(\dd x,\dd\bm{y})
            =\int_{\Gamma\otimes\R} f(\bm{y})\,\ol\nu_n(\dd\bm{y}).
        \end{equation}
    It follows from \eqref{Eq:intertwining-iterate} and
    Theorem~\ref{Thm:semigroup_convergence} that
        \begin{equation}\label{Eq:Kn-semigroup-convergence}
            \lim_{n\to\infty} \sup_{(x,\bm{y})\in V_0\times(\Gamma\otimes\R)}
            \left|K_n^{\lfloor nt\rfloor}\widetilde{f}(x,\bm{y})
            -\mathsf{T}_t^Bf(\bm{y})\right|
            =0.
        \end{equation}
    By using \eqref{Eq:discrete-invariance-iterate} 
    and \eqref{Eq:Kn-semigroup-convergence}, we have
        \begin{align*}
            &\left|\int_{\Gamma\otimes\R}f(\bm{y})\,\ol\nu_n(\dd\bm{y})
            -\int_{\Gamma\otimes\R}\mathsf{T}_t^Bf(\bm{y})\,\ol\nu_n(\dd\bm{y})\right|
            \le \sup_{(x,\bm y)\in V_0\times(\Gamma\otimes\R)}
            \left|K_n^{\lfloor nt\rfloor}\widetilde{f}(x,\bm{y})
            -\mathsf{T}_t^Bf(\bm{y})\right| \to 0
        \end{align*}
    as $n \to \infty$.
    Since $f,\mathsf{T}_t^Bf\in C_\infty(\Gamma\otimes\R)$ and
    $\ol\nu_{n_j}\Longrightarrow \ol{\nu}$ as $j \to \infty$, we obtain
        \[
            \int_{\Gamma\otimes\R}f(\bm{y})\,\ol\nu(\dd\bm{y})
            =\int_{\Gamma\otimes\R}\mathsf{T}_t^Bf(\bm{y})\,\ol\nu(\dd\bm{y}).
        \]
    This means that $\ol\nu$ is an invariant probability measure 
    for $(\mathsf{T}_t^B)_{t\ge0}$.
    Since $B$ is symmetric and positive definite, this semigroup
    has the unique invariant probability measure $\mu_B$ given by
    \eqref{Eq:Gaussian_measure}.
    Therefore, we have $\ol{\nu}=\mu_B$.
    
    \medskip
    \noindent
    \textbf{Step 2}.
    We fix a function $g:V_0\to\R$ and $f\in C_c(\Gamma\otimes\R)$. 
    We write $F(x,\bm{y}):=g(x)f(\bm{y})$.
    By the definition of $K_n$, we have
        \begin{align*}
            K_nF(x,\bm{y})-(Lg)(x)f(\bm{y})
            &=\sum_{e\in(E_0)_x} p_n^B(x,\bm{y},e)g\big(t(e)\big)
            \left\{f\left(\bm{y}+\frac{1}{\sqrt{n}}\ol{\dd\Phi_0}(e)\right)
            -f(\bm{y})\right\}\\
            &\quad+f(\bm{y})\sum_{e\in(E_0)_x}
            \left\{p_n^B(x,\bm{y},e)-p(e)\right\}g\big(t(e)\big).
        \end{align*}
    Since $f$ is uniformly continuous on $\Gamma \otimes \R$ and
    $\|\ol{\dd\Phi_0}\|_\infty<\infty$, 
    the first sum tends to zero uniformly in $(x,\bm{y})$.
    On the other hand,  we have
    $p_n^B(x,\bm{y},e)\to p(e)$ uniformly in $\bm{y} \in \operatorname{supp}f$. 
    Hence, we obtain
        \begin{equation}\label{Eq:quotient-one-step-limit}
            \lim_{n\to\infty}\sup_{(x,\bm{y})\in V_0\times(\Gamma\otimes\R)}
            \left|K_nF(x,\bm{y})-(Lg)(x)f(\bm{y})\right|
            =0.
        \end{equation}
    
    \medskip
    \noindent
    \textbf{Step~3}. 
    By the invariance of $\nu_n$ and \eqref{Eq:quotient-one-step-limit},
    we have
        \begin{align*}
            &\left|\int_{V_0\times(\Gamma\otimes\R)}
            \left\{Lg(x)-g(x)\right\}f(\bm{y})\,\nu_n(\dd x,\dd\bm{y})\right|\\
            &=\left|\int_{V_0\times(\Gamma\otimes\R)}
            \left\{Lg(x)f(\bm{y})-K_nF(x,\bm{y})\right\}\,\nu_n(\dd x,\dd\bm{y})\right|\\
            &\le \sup_{(x,\bm{y})\in V_0\times(\Gamma\otimes\R)}
            \left|Lg(x)f(\bm{y})-K_nF(x,\bm{y})\right| \to 0
        \end{align*}
    as $n\to\infty$.
    Since the function
    $(x,\bm{y})\mapsto\left\{Lg(x)-g(x)\right\}f(\bm{y})$ is bounded and continuous, 
    and $\nu_{n_j} \Longrightarrow \nu$ as $j \to \infty$,
    we obtain
        \begin{equation}\label{Eq:limit-quotient-invariance}
            \int_{V_0\times(\Gamma\otimes\R)}
            Lg(x)f(\bm{y})\,\nu(\dd x,\dd\bm{y})
            =\int_{V_0\times(\Gamma\otimes\R)}
            g(x)f(\bm{y})\,\nu(\dd x,\dd\bm{y}).
        \end{equation}
    This identity holds for every $g \colon V_0\to\R$ and
    $f\in C_c(\Gamma\otimes\R)$.
    
    We now fix a non-negative function
    $f \in C_c(\Gamma\otimes\R)$ and define a finite non-negative invariant measure 
    for the random walk on $X_0$ by
        \[
            a_f(x)
            :=\int_{\Gamma\otimes\R} f(\bm{y})\,\nu(\{x\},\dd\bm{y}),
            \qquad x\in V_0.
        \]
    Then, \eqref{Eq:limit-quotient-invariance} becomes
        \[
            \sum_{x\in V_0}a_f(x)Lg(x)=\sum_{x\in V_0}a_f(x)g(x)
        \]
    for every $g \colon V_0\to\R$, which means that 
    $a_f \colon V_0 \to [0,\infty)$ is invariant under $L$.
    If $a_f$ has positive total mass, its normalization is equal to $m$.
    If its total mass is zero, then $a_f$ is identically zero.
    In either case, we obtain
        \begin{align*}
            a_f(x)
            =m(x)\sum_{x'\in V_0}a_f(x')
            =m(x)\int_{\Gamma\otimes\R}f(\bm{y})\,\ol\nu(\dd\bm{y})
            =m(x)\int_{\Gamma\otimes\R}f(\bm{y})\,\mu_B(\dd\bm{y})
        \end{align*}
    for $x \in V_0$, where the last equality follows from Step 1.
    Since this identity holds for every non-negative
    $f\in C_c(\Gamma\otimes\R)$, we conclude 
        \[
            \nu(\{x\},\dd\bm{y})=m(x)\mu_B(\dd\bm{y}),
            \qquad x\in V_0,
        \]
    which implies $\nu=m\otimes\mu_B$.
    Since we have proved that every subsequence of $\{\nu_n\}_{n=1}^\infty$
    has a further subsequence which converges weakly to $m\otimes\mu_B$,
    we obtain $\nu_n\Longrightarrow m\otimes\mu_B$ as $n\to\infty$. 
\end{proof}

Proposition~\ref{Prop:existence-invariant-measures} and 
Theorem~\ref{Thm:thm-convergence-invariant-measures} readily 
imply Theorem~\ref{Thm:main-invariant-measures}.

\subsection{Explicit invariant measures in the symmetric case}
\label{Eq:explicit-subsection}

We show that the invariant probability measure can be written explicitly 
when the underlying random walk on $X_0$ is $m$-symmetric, that is, 
the transition probability $p$ satisfies \eqref{Eq:symmetry}. 
Under this assumption, we have $\gamma_p=0$ and hence
$\rho_\R(\gamma_p)=\bm0$. Then, 
$\ol{\dd\Phi_0}(e)=\dd\Phi_0(e)$ holds for $e\in E$.
In this subsection, we still assume that $B$ is symmetric and positive definite, but
\eqref{Eq:uniform-nondegeneracy} is not needed.
For $x\in V_0$ and $\bm{y}\in\Gamma\otimes\R$, we put
    \begin{equation}
        Z_{n,x}^B(\bm{y})
        :=
        \sum_{e\in(E_0)_x}
        p(e)\exp\left(-\ve_n
        \langle B\bm{y},\dd \Phi_0(e)\rangle_{g_0}\right).
        \label{Eq:local-normalizing-factor}
    \end{equation}
Then, we have the following. 

\begin{pr}\label{Eq:explicit-reversible-measure}
    Assume that the random walk $\{w_n\}_{n=0}^\infty$ on 
    $X_0$ is $m$-symmetric. Let $\dd \bm{y}$ denote 
    the Lebesgue measure on $(\Gamma\otimes\R,g_0)$. 
    We define
    \begin{equation}
        \mathcal{Z}_n^B
        :=
        \sum_{x\in V_0}m(x)
        \int_{\Gamma\otimes\R}
        Z_{n,x}^B(\bm{y})
        \exp\left(-V_B(\bm{y})\right)\,\dd \bm{y}.
        \label{Eq:explicit-normalizing-constant}
    \end{equation}
    Then, we have $\mathcal{Z}_n^B \in (0, \infty)$, and the probability measure 
    $\mathfrak{m}_n$ on $V_0 \times (\Gamma \otimes \R)$ defined by
    \begin{equation}
        \mathfrak{m}_n
        (\{x\}\times\dd \bm{y})
        :=
        \frac{1}{\mathcal{Z}_n^B}
        m(x)Z_{n,x}^B(\bm{y})
        \exp(-V_B(\bm{y}))\,\dd \bm{y}
        \label{Eq:explicit-reversible-measure-formula}
    \end{equation}
    is reversible with respect to $K_n$, 
    and invariant under $K_n$. 
    In particular, let $\ol{\mathfrak{m}}_n$ be its
    spatial marginal, that is, 
    $\ol{\mathfrak{m}}_n=(\operatorname{pr}_2)_*\mathfrak{m}_n$ on $\Gamma \otimes \R$.
    Then, the sequence $\{\ol{\mathfrak{m}}_n\}_{n=1}^\infty$
    weakly converges to the centered Gaussian measure $\mu_B$ 
    defined by \eqref{Eq:Gaussian_measure} as $n \to \infty$. 
\end{pr}

\begin{proof}
    By the positive definiteness of $B$, there are positive constants $c,C,C_B$, 
    independent of $n$ and $x$ such that
        \begin{equation}\label{Eq:Gaussian-domination}
            0<Z_{n,x}^B(\bm y)e^{-V_B(\bm y)}
            \le e^{-\lambda_-\|\bm y\|_{g_0}^2+C_B\|\bm y\|_{g_0}}
            \le C e^{-c\|\bm y\|_{g_0}^2}, \qquad \bm{y} \in \Gamma \otimes \R.
        \end{equation}
    In particular, we have $\mathcal{Z}_n^B \in (0, \infty)$.
    Moreover, since $B$ is symmetric, we see that 
        \begin{equation*}
            V_B(\bm{y})+\ve_n
            \langle B\bm{y},\dd \Phi_0(\widetilde{e})\rangle_{g_0}
            =V_B\left(
                \bm{y}+\frac{\ve_n}{2}\dd \Phi_0(\widetilde{e})
            \right)
            -\frac{\ve_n^2}{4}V_B(\dd \Phi_0(\widetilde{e}))
        \end{equation*}
    for $e \in E_0$. 
    Hence, we obtain
        \begin{align}
            \mathcal{Z}_n^B
            &=\sum_{x\in V_0}\sum_{e\in(E_0)_x}
            m(x)p(e)\int_{\Gamma\otimes\R}\exp\left(-V_B(\bm{y})-\ve_n
            \langle B\bm{y},\dd \Phi_0(\widetilde{e})\rangle_{g_0}\right) \dd \bm{y} \nn \\
            &=\frac{\pi^{d/2}}{(\det B)^{1/2}}
            \sum_{e\in E_0}\widetilde{m}(e)
            \exp\left(\frac{\ve_n^2}{4}V_B(\dd \Phi_0(\widetilde{e}))\right).
            \label{Eq:explicit-normalizing-constant-evaluated}
        \end{align}
        
    We next prove the reversibility of $\mathfrak{m}_n$. 
    We define the density of $\mathfrak{m}_n$ by
        \[
            \rho_n(x,\bm{y})
            :=\frac{1}{\mathcal{Z}_n^B}m(x)Z_{n,x}^B(\bm{y})\exp(-V_B(\bm{y})),
            \qquad (x,\bm{y})\in V_0\times(\Gamma\otimes\R).
        \]
    We fix $x\in V_0$ and $e\in(E_0)_x$, and put
    $\bm{y}_e:=\bm{y}+\ve_n\dd\Phi_0(\widetilde e)$.
    Since $B$ is symmetric, we have
        \begin{align*}
            V_B(\bm{y}_e)
            &=V_B(\bm{y})+2\ve_n\langle B\bm{y},\dd\Phi_0(\widetilde e)\rangle_{g_0}
            +\ve_n^2V_B(\dd\Phi_0(\widetilde e)),\\
            \ve_n\langle B\bm{y}_e,\dd\Phi_0(\widetilde e)\rangle_{g_0}
            &=\ve_n\langle B\bm{y},\dd\Phi_0(\widetilde e)\rangle_{g_0}
            +\ve_n^2V_B(\dd\Phi_0(\widetilde e)).
        \end{align*}
    Note that $B\bm{y}_e=B\bm{y}+\ve_nB\dd\Phi_0(\widetilde e)$.
    It then follows that
        \begin{equation}
            V_B(\bm{y}_e)-\ve_n\langle B\bm{y}_e,\dd\Phi_0(\widetilde e)\rangle_{g_0}
            =V_B(\bm{y})+\ve_n\langle B\bm{y},\dd\Phi_0(\widetilde e)\rangle_{g_0}.
            \label{Eq:potential-balance-identity}
        \end{equation}
    By using \eqref{Eq:symmetry} and
    \eqref{Eq:potential-balance-identity}, we obtain
        \begin{align}
            \rho_n(x,\bm{y})p_n^B(x,\bm{y},e)
            &=\frac{m(x)p(e)}{\mathcal{Z}_n^B}\exp\left\{-V_B(\bm{y})
            -\ve_n\langle B\bm{y},\dd\Phi_0(\widetilde e)\rangle_{g_0}\right\} \nn\\
            &=\frac{m(t(e))p(\ol e)}{\mathcal{Z}_n^B}\exp\left\{-V_B(\bm{y}_e)
            +\ve_n\langle B\bm{y}_e,\dd\Phi_0(\widetilde e)\rangle_{g_0}\right\}\nn\\
            &=\rho_n(t(e),\bm{y}_e)p_n^B(t(e),\bm{y}_e,\ol e).
            \label{Eq:edgewise-detailed-balance}
        \end{align}
    Therefore, for all bounded measurable functions $f$ and $g$ on
    $V_0\times(\Gamma\otimes\R)$, we obtain
        \begin{align*}
            &\int_{V_0\times(\Gamma\otimes\R)}
            f(x,\bm{y})K_ng(x,\bm{y})\,
            \mathfrak{m}_n(\dd x,\dd \bm{y}) 
            =\int_{V_0\times(\Gamma\otimes\R)}
            g(x,\bm{y})K_nf(x,\bm{y})\,
            \mathfrak{m}_n(\dd x,\dd \bm{y}),
        \end{align*}
    which means that $\mathfrak{m}_n$ is reversible with respect to $K_n$.
    In particular, by taking $f\equiv1$ and using $K_n1=1$, we also obtain
        \[
            \int_{V_0\times(\Gamma\otimes\R)}
            K_ng(x, \bm{y})\,\mathfrak{m}_n(\dd x, \dd\bm{y})
            =\int_{V_0\times(\Gamma\otimes\R)}g(x, \bm{y})\,
            \mathfrak{m}_n(\dd x, \dd \bm{y}),
        \]
    which implies that $\mathfrak{m}_n$ is invariant under $K_n$.
    
    It remains to prove the weak convergence of the marginal distributions.
    We put
        \[
            R_n(\bm{y})
            :=\sum_{x\in V_0}
            m(x)Z_{n,x}^B(\bm{y}), \qquad \bm{y} \in \Gamma \otimes \R. 
        \]
    It then follows from \eqref{Eq:explicit-reversible-measure-formula} 
    that the marginal distribution $\ol{\mathfrak m}_n$ is given by
        \begin{equation}
            \ol{\mathfrak m}_n(\dd \bm{y})
            =\frac{1}{\mathcal{Z}_n^B}
            R_n(\bm{y})\exp(-V_B(\bm{y})) \, \dd \bm{y}.
            \label{Eq:explicit-marginal-density}
        \end{equation}
    For $\bm{y}\in\Gamma\otimes\R$, we have
        \[
            \lim_{n\to\infty}R_n(\bm{y})
            =\sum_{x\in V_0}m(x)\sum_{e\in(E_0)_x}p(e)
            =\sum_{x\in V_0}m(x)=1, \qquad \bm{y} \in \Gamma \otimes \R. 
        \]
    Moreover, it follows that
        \[
            R_n(\bm{y})\exp(-V_B(\bm{y}))
            \le \exp\left(-\lambda_-\|\bm{y}\|_{g_0}^2+C_B\|\bm{y}\|_{g_0}\right), 
            \qquad \bm{y} \in \Gamma \otimes \R,
        \]
    uniformly in $n$, and the right-hand side is integrable on $\Gamma \otimes \R$.
    Therefore, the dominated convergence theorem implies
        \begin{equation}
            \lim_{n\to\infty}\mathcal{Z}_n^B
            =\int_{\Gamma\otimes\R}\exp(-V_B(\bm{y})) \, \dd \bm{y}
            =\frac{\pi^{d/2}}{(\det B)^{1/2}}.
            \label{Eq:normalizing-constant-limit}
        \end{equation}
    Suppose that $f\in C_b(\Gamma\otimes\R)$. 
    By applying \eqref{Eq:explicit-marginal-density} and 
    the dominated convergence theorem, we obtain
        \[
            \lim_{n\to\infty}
            \int_{\Gamma\otimes\R}
            f(\bm{y})\,\ol{\mathfrak m}_n(\dd\bm{y})
            =\frac{(\det B)^{1/2}}{\pi^{d/2}}
            \int_{\Gamma\otimes\R}f(\bm{y})\exp(-V_B(\bm{y})) \, \dd \bm{y}
            =\int_{\Gamma\otimes\R}f(\bm{y})\,\mu_B(\dd\bm{y}),
        \]
    which gives the desired weak convergence. 
\end{proof}

\subsection{Invariant measures on the crystal lattice}
\label{Eq:vertex-subsection}

We assume that the underlying random walk on $X_0$ is
$m$-symmetric. Then, $\gamma_p=0$ follows, 
and the state-dependent random walk is time-homogeneous on $V$.
We fix $\z_*\in\h_1(X_0,\R)$ and put
    \[
        \phi_n(x):=\ve_n\Psi(x,\z_*), \qquad
        \iota_n(x):=(\pi(x),\phi_n(x)), \qquad x\in V.
    \]
The transition operator of this random walk on $V$ is given by
    \[
        \mathsf{P}_nf(x)
        :=\sum_{e\in E_x}p_{n^{-1}}^B(x,\z_*,e)f\big(t(e)\big),
        \qquad x\in V,
    \]
where $f$ is a bounded function on $V$.
It follows from the periodicity of $\Phi_0$ that the map 
$\iota_n \colon V \to V_0 \times (\Gamma \otimes \R)$ is injective.
Moreover, the image $\iota_n(V)$ is invariant under $K_n$, and
    \begin{equation}\label{Eq:P-K}
        \mathsf{P}_n(f\circ\iota_n)(x)
        =K_nf\big(\iota_n(x)\big)
    \end{equation}
holds for every bounded measurable function $f$ on $V_0\times(\Gamma\otimes\R)$.
Thus, the restriction of $K_n$ to $\iota_n(V)$ is identified
with $\mathsf{P}_n$ on $V$. 

\begin{pr}\label{Prop:explicit-vertex-measure}
    Assume that $B$ is symmetric and positive definite with respect
    to $g_0$ and that the underlying random walk is $m$-symmetric.
    \begin{enumerate}[{\rm (1)}]
        \item We have 
            \[
                \widehat{\mathcal{Z}}_n^B
                :=\sum_{x\in V}m(\pi(x))Z_{n,\pi(x)}^B(\phi_n(x))
                \exp\left(-V_B(\phi_n(x))\right) \in(0,\infty).
            \]
        Moreover, the probability measure $\pi_n$ on $V$ given by
            \[
                \pi_n(\{x\})
                :=\frac{1}{\widehat{\mathcal{Z}}_n^B}
                m(\pi(x))Z_{n,\pi(x)}^B(\phi_n(x))
                \exp\left(-V_B(\phi_n(x))\right),
                \qquad x\in V,
            \]
        is the unique invariant probability measure for $\mathsf{P}_n$, 
        and $\mathsf{P}_n$ is reversible with respect to $\pi_n$.
        \item The measure $(\iota_n)_*\pi_n$ is invariant under $K_n$, 
        and the sequence of spatial marginals
            \[
                (\phi_n)_*\pi_n
                =\sum_{x\in V}\pi_n(\{x\})\delta_{\phi_n(x)}, 
                \qquad n \in \N,
            \]
        weakly converges to the centered Gaussian measure $\mu_B$ as $n \to \infty$. 
    \end{enumerate}
\end{pr}

\begin{proof}
    In the same way as in the proof of
    Proposition~\ref{Eq:explicit-reversible-measure}, there exist
    $c,C>0$ independent of $n \in \N$ and $x \in V_0$ such that
        \[
            0<Z_{n,x}^B(\bm{y})\exp\left(-V_B(\bm{y})\right)
            \le C\exp\left(-c\|\bm{y}\|_{g_0}^2\right).
        \]
    For $x\in V_0$, choose a vertex $\widetilde{x} \in V$ with
    $\pi(\widetilde{x})=x$, and put
    $b_x:=\Phi_0(\widetilde{x})-\rho_\R(\z_*) \in \Gamma \otimes \R$.
    Every vertex of $V$ is uniquely written as $\gamma \widetilde{x}$
    with $x\in V_0$ and $\gamma\in\Gamma$.
    By the periodicity of $\Phi_0$, we have
    $\phi_n(\gamma \widetilde{x})=\ve_n(\gamma+b_x)$.
    Hence, we obtain
    \begin{align*}
        \widehat{\mathcal{Z}}_n^B
        &=\sum_{x\in V_0}m(x)\sum_{\gamma\in\Gamma}
        Z_{n,x}^B\left(\ve_n(\gamma+b_x)\right)
        \exp\left(-V_B(\ve_n(\gamma+b_x))\right) \\
        &\le C\sum_{x\in V_0}m(x) \sum_{\gamma\in\Gamma}
        \exp\left(-c\ve_n^2\|\gamma+b_x\|_{g_0}^2\right) \\
        &\le C\sum_{x\in V_0}m(x) \exp\left(c\ve_n^2\|b_x\|_{g_0}^2\right)
        \sum_{\gamma\in\Gamma} \exp\left(-\frac{c\ve_n^2}{2}\|\gamma\|_{g_0}^2\right) 
        < \infty
    \end{align*}
    for $n \in \N$. 
    Since $V_0$ is finite, we obtain $\widehat{\mathcal{Z}}_n^B \in (0, \infty)$.
    
    For $x \in V$ and $e\in E_x$, we put $\bm{y}:=\phi_n(x)$. Then, we have 
    $\phi_n(t(e))=\bm{y}+\ve_n\dd\Phi_0(e)$. 
    Then, the $m$-symmetry and
    \eqref{Eq:potential-balance-identity} lead to
        \begin{align*}
            \pi_n(\{x\})p_{n^{-1}}^B(x,\z_*,e)
            &=\frac{1}{\widehat{\mathcal{Z}}_n^B}m(\pi(x))p(e)
            \exp\left(-V_B(\bm{y})-\ve_n\langle B\bm{y},\dd\Phi_0(e)\rangle_{g_0}\right)\\
            &=\pi_n(\{t(e)\})p_{n^{-1}}^B(t(e),\z_*,\ol e).
        \end{align*}
    Thus, the measure $\pi_n$ satisfies the detailed balance condition for $\mathsf{P}_n$.
    The relation \eqref{Eq:P-K} between $\mathsf{P}_n$ and $K_n$ also shows that
    $(\iota_n)_*\pi_n$ is invariant under $K_n$.
    Since $X$ is connected and all $p_{n^{-1}}^B(x,\z_*,e)$ are positive, 
    $\mathsf{P}_n$ is irreducible on the countable state space $V$.
    Therefore, its invariant probability measure $\pi_n$ is unique.
    
    Finally, we prove the weak convergence of $\{(\phi_n)_*\pi_n\}_{n=1}^\infty$. 
    Since $E_0$ is finite and $\ve_n\to0$, we have
    $Z_{n,x}^B\to1$ as $n \to \infty$ locally uniformly in $\bm{y} \in \Gamma \otimes \R$. 
    Hence, it follows that 
        \begin{equation}\label{Eq:conv-Z}
            Z_{n,x}^B(\bm{y})\exp\left(-V_B(\bm{y})\right) \to \exp(-V_B(\bm{y}))
        \end{equation}
    as $n \to \infty$ locally uniformly in $\bm{y} \in \Gamma \otimes \R$. 
    
    Let $\mathcal{F}$ be a bounded fundamental parallelepiped of
    $\Gamma$, and $\mathrm{vol}_{g_0}(\mathcal{F})$ be its volume with respect to 
    the Albanese metric $g_0$.
    For $x \in V_0$ and $f\in C_b(\Gamma\otimes\R)$, we define
        \[
            S_{n,x}(f)
            :=\mathrm{vol}_{g_0}(\mathcal{F})\ve_n^d
            \sum_{\gamma\in\Gamma}f\left(\ve_n(\gamma+b_x)\right)
            Z_{n,x}^B(\ve_n(\gamma+b_x))\exp\left(-V_B(\ve_n(\gamma+b_x))\right).
        \]
    If $f \in C_c(\Gamma \otimes \R)$, \eqref{Eq:conv-Z} yields
        \begin{equation}\label{Eq:S_n,x(f)}
            \lim_{n \to \infty}S_{n,x}(f)
            =\int_{\Gamma\otimes\R}f(\bm{y})\exp(-V_B(\bm{y}))\,\dd\bm{y}.
        \end{equation}
    To extend this convergence to all $f \in C_b(\Gamma \otimes \R)$, 
    we estimate its tails. We put
    $M:=\sup_{\bm u\in \mathcal{F}}\|\bm u\|_{g_0}$.
    For $x \in V_0$ and $\gamma \in \Gamma$, set
    $\bm{y}_{n,\gamma}:=\ve_n(\gamma+b_x)$.
    Then, for $\bm z$ in the cell $\bm{y}_{n, \gamma}+\ve_n\mathcal{F}$,
    we have $\|\bm z-\bm{y}_{n,\gamma}\|_{g_0}\le M$ and
    $\|\bm{y}_{n,\gamma}\|_{g_0}^2 \ge \|\bm z\|_{g_0}^2/2-M^2$. 
    Therefore, we obtain
        \begin{align*}
            &\mathrm{vol}_{g_0}(\mathcal{F})\ve_n^d
            \sum_{\gamma\in\Gamma,\,\|\bm{y}_{n,\gamma}\|_{g_0}>R}
            Z_{n,x}^B(\bm{y}_{n,\gamma})\exp\left(-V_B(\bm{y}_{n,\gamma})\right)\\
            &\le C\exp(cM^2)\int_{\|\bm z\|_{g_0}>R-M}
            \exp\left(-\frac{c}{2}\|\bm z\|_{g_0}^2\right)\,\dd\bm z \to 0
        \end{align*}
    as $R\to\infty$, uniformly
    in $x$ and $n$. 
    Therefore, \eqref{Eq:S_n,x(f)} also holds for every $f\in C_b(\Gamma\otimes\R)$.
    By the definition of $\pi_n$, we have
        \[
            \sum_{x\in V}\pi_n(\{x\})f(\phi_n(x))
            =\frac{\sum_{x\in V_0}m(x)S_{n,x}(f)}{\sum_{x\in V_0}m(x)S_{n,x}(1)}.
        \]
    Since $V_0$ is finite and $\sum_{x\in V_0}m(x)=1$, we thus obtain
        \[
            \sum_{x\in V}\pi_n(\{x\})f(\phi_n(x))
            \to\frac{\int_{\Gamma\otimes\R}f(\bm{y})\exp(-V_B(\bm{y}))\,\dd\bm{y}}
            {\int_{\Gamma\otimes\R}\exp(-V_B(\bm{y}))\,\dd\bm{y}}
            =\int_{\Gamma\otimes\R}f(\bm{y})\,\mu_B(\dd\bm{y}),
        \]
    which proves the desired weak convergence.
\end{proof}

\section{Examples}
\label{Sect:Examples}

In this section, we give several examples of the modified standard realization 
$\Phi_0$ of a $\Gamma$-crystal lattice $X$ associated with 
a possibly non-symmetric transition probability $p$, 
as well as the limiting Ornstein--Uhlenbeck process associated with 
$B \in \operatorname{End}(\Gamma \otimes \R)$ or 
$\mathscr{B}=\{B_x \in \operatorname{End}(\Gamma \otimes \R)\}_{x \in V_0}$. 
For explicit calculations of modified standard realizations of 
typical crystal lattices, see \cite[Section~7]{IKK}. 
We also give the explicit invariant measures of the 
rescaled state-dependent random walks on $V$ under the $m$-symmetry. 
For the invariant measures below, we take
$\rho_\R(\z_*)=\bm{0}$ so that
$\phi_n(x)=n^{-1/2}\Phi_0(x)$ for $x \in V$.

\begin{ex}\normalfont
    Let $V=\Z$ and $E=\{(i, i+1) \mid i \in \Z\} \cup \{(i, i-1) \mid i \in \Z\}$. 
    The group $\Gamma=\Z$ acts on $X=(V, E)$ by translations.
    The quotient graph $X_0=\Gamma \backslash X=(V_0, E_0)$ consists of one vertex $x$ 
    and two oriented loops $e_+$ and $e_-$ with $\ol{e_+}=e_-$. 
    Let $p : E_0=\{e_+, e_-\} \to (0, 1)$ be a transition probability on $X_0$
    defined by 
    $p(e_+)=p_0$ and $p(e_-)=1-p_0$, where $p_0 \in (0, 1)$. 
    The normalized invariant measure $m$ satisfies $m(x)=1$. 
    If $p_0 \neq 1/2$, then the random walk is non-symmetric and
    $\gamma_p=(2p_0-1)e_+$. Hence, the asymptotic direction is 
    $\rho_{\R}(\gamma_p)=2p_0-1$. 
    By solving \eqref{Eq:modified_harmonic_realization}, 
    the modified harmonic realization $\Phi_0$ is given by
    $\Phi_0(0)=0$ and $\Phi_0(i)=i$ for $i \in V$. 

    For $B=\theta>0$, the limiting process solves 
    $\dd Y_t=-\theta Y_t\,\dd t+\dd W_t$, 
    where $W$ is standard Brownian motion with respect to $g_0$. 
    We further assume $p_0=1/2$.
    In this case, we have $m(x)=1$ and $\gamma_p=0$.
    Moreover, $g_0$ coincides with the standard Euclidean metric on $\R$. 
    Since $\dd\Phi_0(e_\pm)=\pm1$ and $\phi_n(k)=k/\sqrt n$, 
    Proposition~\ref{Prop:explicit-vertex-measure} gives
        \begin{equation}
            \pi_n(\{k\})
            =\frac{1}{\widehat{\mathcal{Z}}_n^B}
            \exp\left(-\frac{\theta k^2}{n}\right)
            \cosh\left(\frac{\theta k}{n}\right),
            \qquad k\in\Z.
            \label{Eq:example-line-vertex}
        \end{equation}
    This is a reversible invariant probability measure
    of the state-dependent random walk on $V=\Z$.
    Moreover, the sequence
        \[
            (\phi_n)_*\pi_n
            =\sum_{k\in\Z}\pi_n(\{k\})\delta_{k/\sqrt n}, \qquad n \in \N,
        \]
    weakly converges to the one-dimensional Gaussian measure 
    $\mu_B(\dd y)=\sqrt{\theta/\pi}\,e^{-\theta y^2}\,\dd y$
    on $\Gamma \otimes \R \cong \R$ as $n \to \infty$. 
\end{ex}

\begin{ex}\normalfont
    Let $V=\Z^2$ and $X=(V,E)$ be the \emph{triangular lattice}. 
    We regard $X$ as the graph whose oriented edges are given by the
    increments $\pm \e_1$, $\pm \e_2$, and $\pm(-\e_1-\e_2)$,
    where $\e_1=(1,0)$ and $\e_2=(0,1)$. 
    The group $\Gamma=\Z^2=\la \sigma_1, \sigma_2\ra$ acts on $X$ by 
    $\sigma_1(\bm{i})=(i_1+1, i_2)$ and $\sigma_2(\bm{i})=(i_1, i_2+1)$
    for $\bm{i}=(i_1, i_2) \in V$. 
    The quotient graph $X_0=\Gamma\backslash X=(V_0,E_0)$ consists of one
    vertex $x$ and three oriented loops
    $e_1, e_2, e_3$ together with their inverse loops.
    Let $p \colon E_0 \to (0,1)$ be a transition probability defined by
        \[
            p(e_1)=\alpha,\quad p(\ol e_1)=\alpha', \quad 
            p(e_2)=\beta,\quad p(\ol e_2)=\beta', \quad
            p(e_3)=\gamma,\quad p(\ol e_3)=\gamma',
        \]
    where $\alpha+\alpha'+\beta+\beta'+\gamma+\gamma'=1$. 
    Since $m(x)=1$, we have 
        \begin{align*}
            \gamma_p
            &=(\alpha-\alpha')e_1+(\beta-\beta')e_2+(\gamma-\gamma')e_3, \\
            \rho_{\R}(\gamma_p)
            &=(\alpha-\alpha')\sigma_1+(\beta-\beta')\sigma_2
            +(\gamma-\gamma')(-\sigma_1-\sigma_2)  \\
            &=\{(\alpha-\alpha')-(\gamma-\gamma')\}\sigma_1
            +\{(\beta-\beta')-(\gamma-\gamma')\}\sigma_2.
        \end{align*}
    The modified harmonic realization \(\Phi_0:X\to\Gamma\otimes\R\) is then given by
        \[
            \Phi_0(0,0)=0,\qquad
            \Phi_0(\bm{i})=i_1\sigma_1+i_2\sigma_2,
            \qquad \bm{i}=(i_1,i_2)\in\Z^2.
        \]
    In particular, if we put
    $\alpha-\alpha'=\beta-\beta'=\gamma-\gamma'$, 
    then we have $\rho_{\R}(\gamma_p)=0$. 
    Thus, the random walk may be non-symmetric, while its asymptotic direction vanishes
    (see e.g., \cite{IKT, IKK} for more details).

    Let $B \in \operatorname{End}(\Gamma\otimes\R)$. 
    Then, by using Theorems~\ref{Thm:semigroup_convergence} and
    \ref{Thm:process_convergence}, we capture the
    $(\Gamma\otimes\R,g_0)$-valued Ornstein--Uhlenbeck process which solves \eqref{Eq:SDE}. 
    This example shows that, even when we treat a non-symmetric random walk with vanishing
    asymptotic direction, a non-trivial Ornstein--Uhlenbeck process arises as the scaling limit
    under the state-dependent perturbation provided that $B \neq O_{\Gamma \otimes \R}$.

    We assume that $\alpha=\alpha'$,
    $\beta=\beta'$, and $\gamma=\gamma'$, and that $B$ is symmetric
    and positive definite with respect to $g_0$.
    Then the underlying random walk on $X_0$ is $m$-symmetric.
    For $\bm{i}=(i_1,i_2)\in V=\Z^2$, put
        \[
            \bm{r}_{\bm i}:=\Phi_0(\bm i)=i_1\sigma_1+i_2\sigma_2.
        \]
    Then, Proposition~\ref{Prop:explicit-vertex-measure} implies that the state-dependent
    random walk on $V$ has the reversible invariant probability measure
    \begin{align*}
        \pi_n(\{\bm i\})
        &=\frac{1}{\widehat{\mathcal{Z}}_n^B}\exp\left(-\frac{\langle B\bm{r}_{\bm i},
        \bm{r}_{\bm i}\rangle_{g_0}}{n}\right)
        \Bigg\{2\alpha\cosh\left(
        \frac{\langle B\bm{r}_{\bm i},\sigma_1\rangle_{g_0}}{n}\right)
        +2\beta\cosh\left(\frac{\langle B\bm{r}_{\bm i},\sigma_2\rangle_{g_0}}{n}\right)\\
        &\quad +2\gamma\cosh
        \left(\frac{\langle B\bm{r}_{\bm i},\sigma_1+\sigma_2\rangle_{g_0}}{n}\right)\Bigg\}, 
        \qquad \bm{i}=(i_1,i_2) \in \Z^2.
    \end{align*}
\end{ex}

\begin{ex}\normalfont
    Let $X=(V,E)$ be the \emph{hexagonal lattice}. We describe it as a
    $\Z^2$-crystal lattice whose quotient graph
    $X_0=\Gamma\backslash X=(V_0,E_0)$ has two vertices
    $V_0=\{x_0,x_1\}$ and 
    $E_0=\{e_0, e_1, e_2\} \cup \{\ol{e}_0, \ol{e}_1, \ol{e}_2\}$, 
    where each $e_i$, $i=0, 1, 2$, has the orientation from $x_0$ to $x_1$. 
    Moreover, we choose
    the covering transformation so that the cycles
    $e_1\ol{e}_0$ and $e_2\ol{e}_0$
    correspond to the generators
    $\sigma_1, \sigma_2$
    of $\Gamma$, respectively.
    Let $p \colon E_0 \to (0,1)$ be a transition probability defined by
        \[
            p(e_i)=p_i,\qquad p(\ol e_i)=q_i,\qquad i=0,1,2,
        \]
    where $p_0+p_1+p_2=1$ and $q_0+q_1+q_2=1$.
    Since $m(x_0)=m(x_1)=1/2$ and $(p_0-q_0)+(p_1-q_1)+(p_2-q_2)=0$, we have
        \begin{align*}
            \gamma_p
            &=\frac{1}{2}(p_0-q_0)e_0 +\frac{1}{2}(p_1-q_1)e_1
            +\frac{1}{2}(p_2-q_2)e_2,\\
            \rho_{\R}(\gamma_p)
            &=\frac{1}{2}(p_1-q_1)\sigma_1
            +\frac{1}{2}(p_2-q_2)\sigma_2 .
        \end{align*}
    We choose lifts $\widetilde{\x}_0, \widetilde{\x}_1 \in V$ of $x_0, x_1$
    so that a lift of $e_0$ joins $\widetilde{\x}_0$ and $\widetilde{\x}_1$
    and $\Phi_0(\widetilde{\x}_0)=(0,0)$. 
    Then, it follows from \eqref{Eq:modified_harmonic_realization} that 
        \[
            \Phi_0(\widetilde{\mathbf{x}}_1)=-\frac{1}{2}(p_1+q_1)\sigma_1
            -\frac{1}{2}(p_2+q_2)\sigma_2,
        \]
    and $\Phi_0$ is extended to $V$ by $\Gamma$-equivariance. 
    
    Let $\mathscr{B}=\{B_{x_0},B_{x_1}\} \subset \operatorname{End}(\Gamma \otimes \R)$ and put
        \[
            B_{\Phi_0}
            =\frac{1}{2} Q_{\Phi_0}(x_0)B_{x_0}
            +\frac{1}{2} Q_{\Phi_0}(x_1)B_{x_1}.
        \]
    In the symmetric case $p_i=q_i$ for $i=0,1,2$, 
    we have $Q_{\Phi_0}(x_0)=Q_{\Phi_0}(x_1)=I_{\Gamma\otimes\R}$ 
    from Lemma~\ref{Lem:covariance_matrix}, and $B_{\Phi_0}=(B_{x_0}+B_{x_1})/2$. 
    For $B_{x_0}=2\theta I_{\Gamma\otimes\R}$ and $B_{x_1}=O_{\Gamma\otimes\R}$ for $\theta>0$, 
    the limiting process is the isotropic Ornstein--Uhlenbeck process. 
    For $B_{x_0}=C$ and $B_{x_1}=-C$ with $C\ne0$, the limiting process is a 
    standard Brownian motion on $(\Gamma \otimes\R,g_0)$. 
    In this case, the perturbation effect induced by $\omega_\ve^{\mathscr{B}}$ is non-trivial, 
    but its homogenized effect $B_{\Phi_0}$ cancels out.

    We assume that $p_j=q_j$ for $j=0,1,2$
    and $B_{x_0}=B_{x_1}=B$, where $B$ is symmetric and positive
    definite with respect to $g_0$.
    Then, the underlying random walk on $X_0$ is $m$-symmetric and we have
    $m(x_0)=m(x_1)=1/2$.
    We put 
        \[
            \bm{a}_0=-p_1\sigma_1-p_2\sigma_2,\qquad
            \bm{a}_1=\bm{a}_0+\sigma_1,\qquad
            \bm{a}_2=\bm{a}_0+\sigma_2.
        \]
    For $x\in V$, we also put $\bm{r}_x:=\Phi_0(x)$.
    By Proposition~\ref{Prop:explicit-vertex-measure}, the state-dependent
    random walk on $V$ has the reversible invariant probability measure given by
        \[
            \pi_n(\{x\})
            =\begin{cases}
                \displaystyle \frac{1}{2\widehat{\mathcal{Z}}_n^B}
                \exp\left(-\frac{\langle B\bm{r}_x,\bm{r}_x\rangle_{g_0}}{n}\right) 
                \sum_{j=0}^2p_j \exp\left(-\frac{\langle B\bm{r}_x,\bm{a}_j\rangle_{g_0}}{n}\right),
                &\text{if }\pi(x)=x_0,\\
                \displaystyle \frac{1}{2\widehat{\mathcal{Z}}_n^B}
                \exp\left(-\frac{\langle B\bm{r}_x,\bm{r}_x\rangle_{g_0}}{n}\right) 
                \sum_{j=0}^2p_j \exp\left(\frac{\langle B\bm{r}_x,\bm{a}_j\rangle_{g_0}}{n}\right),
                &\text{if }\pi(x)=x_1. 
            \end{cases}
        \]
\end{ex}

\smallskip
\noindent
\textbf{Acknowledgements.} 
The author was supported by
JSPS KAKENHI Grant Numbers 23K12986 and 23K03155.



\end{document}